\documentclass[11pt,a4paper]{article}
\usepackage[margin=25mm,top=23mm,bottom=24mm,headheight=15pt,headsep=7mm,footskip=12mm]{geometry}
\usepackage[T1]{fontenc}
\usepackage{amsmath,amssymb,amsthm,mathpazo}
\usepackage[scaled=.91]{helvet}
\usepackage{microtype,xcolor,fancyhdr}
\usepackage{titlesec}
\usepackage{tikz,booktabs,float}
\definecolor{ink}{HTML}{1B2B38}
\definecolor{accent}{HTML}{006574}
\definecolor{muted}{HTML}{496072}
\usepackage[colorlinks=true,linkcolor=accent,citecolor=accent,urlcolor=accent,bookmarksdepth=2]{hyperref}
\hypersetup{pdftitle={A spectral Riemann hypothesis for compact rank-one symmetric spaces},pdfauthor={Hao Xu and Jingyuan Xu}}
\newtheorem{theorem}{Theorem}[section]
\newtheorem{proposition}[theorem]{Proposition}
\newtheorem{lemma}[theorem]{Lemma}
\newtheorem{corollary}[theorem]{Corollary}
\theoremstyle{definition}
\newtheorem{conjecture}[theorem]{Conjecture}
\newtheorem{question}[theorem]{Question}
\titleformat{\section}{\normalfont\Large\bfseries\color{accent}}{\thesection}{.75em}{}
\titleformat{\subsection}{\normalfont\large\bfseries\color{ink}}{\thesubsection}{.65em}{}
\titlespacing*{\section}{0pt}{2.5ex plus .7ex minus .1ex}{1.1ex}
\titlespacing*{\subsection}{0pt}{2.2ex plus .4ex minus .1ex}{.7ex}
\titlespacing*{\paragraph}{0pt}{1.35ex plus .2ex}{.6em}
\begin{document}
\color{ink}
\thispagestyle{plain}
\noindent{\sffamily\small\bfseries\color{accent} SPECTRAL GEOMETRY \quad / \quad ANALYTIC NUMBER THEORY}\par
\vspace{.8em}
\noindent{\fontsize{23}{27}\selectfont\bfseries\raggedright A spectral Riemann hypothesis for\\ compact rank-one symmetric spaces\par}
\vspace{.55em}
\noindent{\large\textbf{Hao Xu} and \textbf{Jingyuan Xu}\par}
\medskip
\noindent\textbf{Abstract.}
On the unit circle the spectral zeta function in the frequency variable
is $2\zeta(s)$. The assertion that every nonreal zero has real part
at least $1/2$ is then equivalent to the Riemann hypothesis.
We conjecture the same bound for every compact rank-one symmetric space
with its standard metric, with strict inequality in dimensions at least two.
Write $b(M)$ for the infimum of the real parts of the nonreal zeros.
In our companion paper~\cite{XuXu} we proved the conjecture for every
round sphere $S^n$ with $n\ge2$ and showed that $b(S^n)>1/2$ for each
such $n$. Here we give computer-assisted proofs that $b(M)>1/2$ for
$\mathbb{RP}^2$, $\mathbb{RP}^3$ and $\mathbb{CP}^m$ with $2\le m\le5$.

\begingroup
\setcounter{tocdepth}{1}
\setlength{\parskip}{0pt}
\hypersetup{linkcolor=ink}
\tableofcontents
\endgroup
\clearpage

\section{The conjecture and the classification problem}\label{sec:intro}
Let $M$ be a closed connected Riemannian manifold of positive dimension $d$. Write $0=\lambda_0<\lambda_1\le\lambda_2\le\cdots$ for the eigenvalues of its nonnegative scalar Laplacian, repeated with multiplicity. We use the frequency convention
\begin{equation}\label{eq:def}
 Z_M(s)=\operatorname{Tr}'(-\Delta_M)^{-s/2}
       =\sum_{j\ge1}\lambda_j^{-s/2},\qquad \operatorname{Re} s>d .
\end{equation}
The prime removes the constants. Weyl's law gives absolute convergence in the stated half-plane. The heat expansion gives meromorphic continuation to $\mathbb C$, as recalled in Section~\ref{sec:history}. The only possible poles are simple and occur at real points $d-2j$, $j\ge0$, with the nonpositive even integers regular. The real coefficients imply $Z_M(\bar s)=\overline{Z_M(s)}$. Replacing the metric by $R^2$ times itself multiplies $Z_M$ by $R^s$ and preserves every zero and pole with its multiplicity.

\subsection{A spectral Riemann hypothesis}
On the unit circle $Z_{S^1}(s)=2\zeta(s)$. Reflection of the nonreal zeros about $\operatorname{Re} s=1/2$ makes a one-sided bound equivalent to the Riemann hypothesis.

\begin{conjecture}[Spectral Riemann hypothesis for compact rank-one symmetric spaces]\label{con:main}
Let $M$ be a compact rank-one symmetric space with its standard metric, up to scale. Then
\[
 \boxed{\quad Z_M(\rho)=0,\quad \operatorname{Im}\rho\ne0
        \quad\Longrightarrow\quad \operatorname{Re}\rho\ge\tfrac12.\quad}
\]
Equality can occur only when $M$ is a circle.
\end{conjecture}

In~\cite[Theorem~1.1]{XuXu} we proved Conjecture~\ref{con:main}
for every round $S^n$ with $n\ge2$. This includes $\mathbb{CP}^1$ and
$\mathbb{HP}^1$, isometric up to scale to $S^2$ and $S^4$, respectively.
In the convention $\operatorname{Tr}'(-\Delta_M)^{-z}$ the proposed
bound is $\operatorname{Re}z\ge1/4$.

\subsection{A broader research question}
Define the spectral invariant
\[
 b(M)=\inf\{\operatorname{Re}\rho: Z_M(\rho)=0,\ \operatorname{Im}\rho\ne0\},
 \qquad \inf\varnothing=+\infty .
\]
\begin{question}\label{q:class}
Which closed connected Riemannian manifolds satisfy $b(M)\ge1/2$? Among these manifolds, which have a nonreal zero on $\operatorname{Re} s=1/2$, and which have $b(M)>1/2$?
\end{question}

\begin{table}[H]
\centering\small
\setlength{\abovecaptionskip}{0pt}
\caption{How sharp is the boundary $\operatorname{Re} s=1/2$?}\label{tab:sharp}
\smallskip
\begin{tabular*}{.98\linewidth}{@{}l@{\extracolsep{\fill}}ll@{}}
\toprule
Manifold $M$ & Bound on $b(M)$ & Justification\\
\midrule
$S^1$ & $b(M)=1/2$ if and only if RH holds & Section~\ref{sec:history}\\
$S^n$, $n\ge2$ & $1/2<b(M)\le n$ & \cite[Prop.~20.1 and \S21.4]{XuXu}\\
$S^2$ & $1/2<b(M)<0.686410638884$ & \cite[Table~3]{XuXu}\\
$S^3$ & $1/2<b(M)<1.694843939651$ & \cite[\S21.3 and data]{XuXu}\\
$S^4$ & $1/2<b(M)<2.968182348914$ & \cite[Table~3]{XuXu}\\
$S^5$ & $1/2<b(M)<3.631641550016$ & \cite[Table~3]{XuXu}\\
\midrule
$\mathbb{RP}^2$ & $1/2<b(M)<0.769596$ & Theorem~\ref{thm:projective}\\
$\mathbb{RP}^3$ & $1/2<b(M)\le3$ & Theorem~\ref{thm:projective}\\
$\mathbb{CP}^2$ & $5/2<b(M)<2.667079165$ & Theorem~\ref{thm:projective}\\
$\mathbb{CP}^m$, $3\le m\le5$ & $1/2<b(M)\le2m$ & Theorems~\ref{thm:main} and~\ref{thm:right}\\
\bottomrule
\end{tabular*}
\end{table}

\noindent
Hardy's theorem~\cite{Hardy} makes $1/2$ optimal when the circle is included.
For round spheres of dimension at least two it remains open whether
$\inf_{n\ge2} b(S^n)>1/2$.

\clearpage
\noindent\textbf{The spherical bounds in Table~\ref{tab:sharp}.}
Fix $n\ge2$ and $1/2<c<n-1$. By~\cite[Theorems~1.1 and~5.1]{XuXu},
only finitely many nonreal zeros have $\operatorname{Re}\rho\le c$,
and all of them have real part greater than $1/2$. Hence $b(S^n)>1/2$.
For every $\epsilon>0$ there are nonreal zeros in
$n<\operatorname{Re}s<n+\epsilon$ by~\cite[Proposition~20.1]{XuXu},
so $b(S^n)\le n$.

For $2\le n\le5$, a nonreal zero in the open disk of radius $10^{-11}$ about
$z$ gives $b(S^n)<\operatorname{Re}z+10^{-11}$. We use the disks
in~\cite[Table~3]{XuXu} for $n=2,4,5$. For $S^3$ the data
in~\cite[\S21.3]{XuXu} give a center with real part
$1.6948439396409426447135$ at height approximately $103.971398227$.
Each upper bound is below $n-1$. Taking $c$ between the bound and $n-1$
gives a nonempty finite set of zeros with $\operatorname{Re}\rho\le c$
and $\operatorname{Im}\rho\ne0$. Their least real part equals $b(S^n)$.
This proves attainment without identifying the minimizing zeros.

\subsection{Results for complex projective spaces}
Let $\mathbb{CP}^m$ carry the Fubini--Study metric of holomorphic sectional curvature four. For this space $m$ denotes the complex dimension and $d=2m$ the real dimension. We remove a nonvanishing factor by writing
\[
 P_m(s)=2^s Z_{\mathbb{CP}^m}(s).
\]
\begin{theorem}\label{thm:main}
For each $m\in\{2,3,4,5\}$ there exists $\delta_m>0$ such that every nonreal zero of $P_m$ satisfies $\operatorname{Re}\rho\ge1/2+\delta_m$. All its real zeros are simple. There is exactly one in each of the intervals
\[
 (2j,2j+2)\quad (1\le j<m),\qquad
 (-2r-2,-2r)\quad (r\ge1),
\]
and there are no other real zeros.
\end{theorem}

These examples have real dimensions $4,6,8,10$.
The proof is independent of the spherical zero bounds.

\medskip\noindent\textbf{How the count works.}
For each fixed $m\ge2$ we compare $P_m$ with a translated Hurwitz zeta function $F_m$ in $\operatorname{Re} s\le1/2$. Its zeros there are precisely $-1,-3,-5,\ldots$. A large left half-disk will contain $N+1$ of these comparison zeros. On its boundary $P_m/F_m$ has winding number $-1$ in each of our four cases, so $P_m$ has exactly $N$ zeros in the half-disk. Its signs at the negative even integers supply $N$ distinct real zeros there. This accounts for every zero with multiplicity.

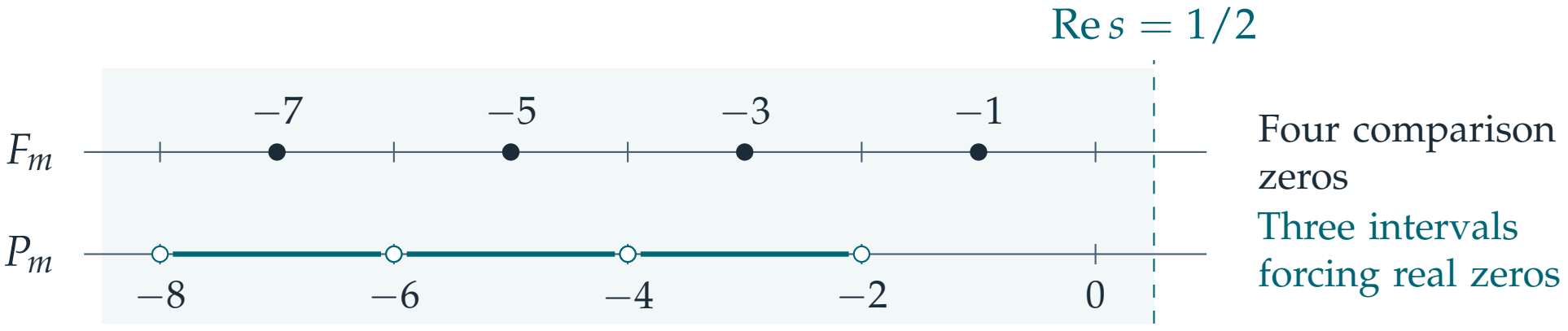
\begin{center}
\begin{tikzpicture}[x=0.95cm,y=0.83cm,font=\small]
 \fill[accent!5] (-8.5,-.68) rectangle (.5,1.82);
 \draw[muted,thin] (-8.65,0)--(.95,0) (-8.65,1)--(.95,1);
 \draw[accent,dashed] (.5,-.68)--(.5,1.90);
 \node[above,accent] at (.5,1.90) {$\operatorname{Re} s=1/2$};
 \node[left] at (-8.75,1) {$F_m$};
 \node[left] at (-8.75,0) {$P_m$};
 \foreach \x in {-8,-6,-4,-2,0}{
   \draw[muted] (\x,-.1)--(\x,.1) (\x,.9)--(\x,1.1);
   \node[below,font=\footnotesize] at (\x,-.1) {$\x$};
 }
 \foreach \x in {-7,-5,-3,-1}{
   \fill[ink] (\x,1) circle (2pt);
   \node[above,font=\footnotesize] at (\x,1.08) {$\x$};
 }
 \foreach \x in {-8,-6,-4}{
  \draw[accent,line width=1.2pt] (\x+.11,0)--(\x+1.89,0);
  \draw[accent,fill=white] (\x,0) circle (1.8pt) (\x+2,0) circle (1.8pt);
 }
 \node[anchor=west,align=left,text width=3.0cm,font=\footnotesize] at (1.25,1) {Four comparison\\zeros};
 \node[anchor=west,align=left,text width=3.0cm,font=\footnotesize,text=accent] at (1.25,0) {Three intervals\\forcing real zeros};
\end{tikzpicture}
\par\smallskip
\small Real-axis segment for $N=3$. Each bar spans an open interval containing a zero.\\
The argument principle will be applied for all sufficiently large $N$.
\end{center}

We certify the winding on a finite segment by interval arithmetic and
estimate the remaining contour analytically. A derivative estimate
counts the positive real zeros. Theorem~\ref{thm:right} gives infinitely
many zeros with $2m<\operatorname{Re}s<2m+\epsilon$ for each $\epsilon>0$.

\medskip\noindent\textbf{Scope.}
The proof of Theorem~\ref{thm:projective} begins in Section~\ref{sec:projective}
and concludes in Section~\ref{sec:projectcount}. Figures~\ref{fig:cp2} and~\ref{fig:rp2}
show the nonreal zeros of the complex and real projective planes
with $0<\operatorname{Im}s\le100$.

Beyond the circle, the remaining cases are
$\mathbb{RP}^n$ for $n\ge4$, $\mathbb{CP}^m$ for $m\ge6$,
$\mathbb{HP}^m$ for $m\ge2$ and the Cayley plane.
The survey in Section~\ref{sec:history} is selective and does not establish priority.

\medskip
\noindent{\bf Disclosure of AI assistance.}
GPT was used as an assistive tool for literature search
and proof development.
The authors take full responsibility for all content of this paper.

\clearpage
\section{Historical background}\label{sec:history}

\subsection{The role of the circle}

The exponent in a spectral zeta function matters when comparing
statements about zeros. The eigenvalues of the positive scalar
Laplacian on the unit circle are $k^2$, with $k\in\mathbb Z$. Removing
the constant eigenfunction and counting both signs gives
\[
 Z_{S^1}(s)=2\sum_{k=1}^{\infty}k^{-s}=2\zeta(s)
 \qquad(\operatorname{Re} s>1).
\]
In his 1859 memoir Riemann \cite{Riemann} connected the zeros of
the continued zeta function to the distribution of primes. Using
frequencies $\sqrt{\lambda}$ puts his question about zeros in its
original variable. With eigenvalues in the
denominator, the same function would be written $2\zeta(2z)$ and the
line in question would be $\operatorname{Re} z=1/4$.

For the circle, the functional equation pairs each nonreal zero
$\rho$ with $1-\rho$ \cite{Titch}. A lower bound $\operatorname{Re}\rho\ge1/2$
for every such zero also supplies the opposite bound by reflection.
This accounts for the equivalence with the Riemann hypothesis.
In 1914 Hardy \cite{Hardy} proved that infinitely many zeros lie on the line,
so a strict lower bound for all nonreal zeros fails on the circle.
The geometric formulation has a classical antecedent as well.
In 1997 Li \cite{Li} characterized the Riemann hypothesis by
nonnegativity of a sequence of logarithmic derivatives. His sums
over the zeros involve powers of $1-1/\rho$. The identity
\[
 1-\left|1-\frac{1}{\rho}\right|^2
   =\frac{2\operatorname{Re}\rho-1}{|\rho|^2}\qquad(\rho\ne0)
\]
relates the half-plane to the unit disk. In particular the
conjecture puts the images of nonreal zeros in the open disk for
$d\ge2$, and on its boundary for the circle by reflection.

\subsection{From the sphere to compact symmetric spaces}

Minakshisundaram studied the spherical zeta function in 1949
\cite{Min}. In the same year Minakshisundaram and Pleijel
\cite[\S7]{MP} related spectral zeta functions on closed manifolds
to the asymptotics of the heat kernel. To see why dimension enters,
write $H(t)$ for the full scalar heat trace on a closed connected
$d$-manifold. In the eigenvalue variable $z=s/2$ one has
\[
 \Gamma(z)Z_M(2z)
 =\int_0^\infty t^{z-1}\bigl(H(t)-1\bigr)\,dt
 \qquad(\operatorname{Re} z>d/2).
\]
The subtracted unit is the contribution of the kernel. If
$H(t)\sim\sum_{j\ge0}A_jt^{j-d/2}$, integrating finitely many
terms on $(0,1)$ gives a contribution $A_j/(z+j-d/2)$ from each
term and $-1/z$ from the subtraction. The small-time remainder
extends the formula to successively larger half-planes, while the
large-time integral is entire by exponential decay. For integers $r\ge0$
the residue of $\Gamma$ at $-r$ is $(-1)^r/r!$, so
\[
 Z_M(-2r)+\mathbf{1}_{r=0}=
 \begin{cases}
  0,&d\ \text{odd},\\
  (-1)^r r!\, A_{d/2+r},&d\ \text{even}.
 \end{cases}
\]
In particular the negative even zeros in odd dimension are a general
consequence of heat asymptotics. In even dimension a sign assertion
at the same points requires information about individual coefficients.

In 1976 Cahn and Wolf \cite{CW} computed heat trace expansions for compact symmetric
spaces of rank one. In dimension at least two this family consists
of round spheres, real, complex and quaternionic projective spaces
and the Cayley plane, with coincidences in low dimensions up to scale. In 1978 Ikeda and Taniguchi
\cite{Ikeda} described the Laplace spectra on spheres and complex
projective spaces, including the spectra on forms. Here only the
scalar spectrum enters. A constant rescaling of all positive
eigenvalues by $c>0$ gives the factor $c^{-s/2}$ in the zeta function
and leaves the zero set unchanged.

In 1994 Carletti and Monti Bragadin \cite{CM} developed an
expansion in Hurwitz zeta functions for spheres. Their subsequent functional
equation for spheres \cite[p.~267]{CM95} compares the eigenvalue arguments
$-v$ and $v-1$ and involves an auxiliary function built from a
Bessel series. In the frequency convention these arguments become
$-2v$ and $2v-2$. This identity supplies no direct pairing of the
zeros at $\rho$ and $1-\rho$. Camporesi \cite{Camp} and Ikeda
\cite{Ike00} treated zeta functions across the rank-one family.
Teo \cite{Teo} gave further formulas for spheres and real projective
spaces.

In our companion paper~\cite[Theorem~1.1]{XuXu} we proved the strict
half-plane bound for every $S^n$ with $n\ge2$. Since
$Z_{S^n}(1/2)<0$ by~\cite[Theorem~4.2]{XuXu}, the line $\operatorname{Re}s=1/2$ is
zero-free. The proof compares a zero count obtained from a winding
number with a lower bound on the real zero count. For $2\le n\le24$ we
certify the winding separately in each dimension. For $n\ge25$
we vary the dimension parameter continuously in two integral
representations, one for each parity. We also classify all real
zeros for $S^2$ and $S^3$ in~\cite[Theorem~1.2]{XuXu}.
The quotient $S^n\to\mathbb{RP}^n$ preserves local curvature but
removes all odd spherical harmonics. The zero bounds for the
quotient therefore require a separate argument.

\subsection{Complex projective spaces}

The scalar spectrum of $\mathbb{CP}^m$ in the normalization of
holomorphic sectional curvature four illustrates the usefulness
of a quadratic denominator. In this normalization the scalar eigenvalues and multiplicities \cite{Ikeda}
for $k\ge1$ are
\[
 \lambda_k=4k(k+m),\qquad
 d_k=\binom{k+m}{m}^{\!2}-\binom{k+m-1}{m}^{\!2}.
\]
At $m=1$ this yields $d_k=2k+1$ and
$2^s Z_{\mathbb{CP}^1}(s)=Z_{S^2}(s)$. In higher complex dimensions
the multiplicity remains a polynomial in $k$, of degree $2m-1$.
Spreafico \cite[\S3]{Spreafico} studied the poles and residues
in the course of computing regularized determinants.
The poles at $z=1,\ldots,m$ correspond to $s=2,4,\ldots,2m$.
The change of variable doubles each residue, and the normalization
$P_m(s)=2^s Z_{\mathbb{CP}^m}(s)$ further multiplies it by $2^s$
evaluated at the pole. We derive the scalar normalization directly
in Section~\ref{sec:series}.

Gilkey and Miatello \cite{GM} investigated the growth of heat
coefficients on locally symmetric spaces, including complex
projective spaces. Hajli \cite{Hajli} studied spectral zeta functions
and special values for projective spaces and spheres. These results
provide a setting for the real-axis questions here. For instance,
positive residues already force a sign change between successive
poles. They leave open how many times the function changes sign in
the interval and where its nonreal zeros can occur.

\subsection{Flat tori and the scope of the question}

For a flat torus $\mathbb R^d/L$, write $L^*$ for the dual lattice
with the convention $\langle v,L\rangle\subset\mathbb Z$. The
Fourier basis gives the classical Epstein zeta function
\cite{Epstein} up to an elementary factor,
\[
 Z_{\mathbb R^d/L}(s)=(2\pi)^{-s}E_{L^*}(s/2),
 \qquad E_L(z)=\sum_{v\in L\setminus\{0\}}|v|^{-2z}.
\]
The Epstein functional equation exchanges $L$ and $L^*$ and sends
$z$ to $d/2-z$, hence $s$ to $d-s$. The gamma and scale factors
are finite and nonzero at nonreal arguments. In two dimensions
the dual is similar to the original lattice, so this reflection
acts on the zero set of the same torus.

Already in 1936 Davenport and Heilbronn \cite{DH} established the
existence of infinitely many zeros in $\operatorname{Re} z>1$ for Epstein zeta
functions of positive definite integral binary quadratic forms of
fundamental discriminant with class number greater than one.
Lee \cite{Lee} gives the arithmetic background and further
zero-counting results. The series is positive on the real interval
$z>1$, so the zeros in question are nonreal. Reflection produces
infinitely many zeros in $\operatorname{Re} s<0$ for the corresponding flat tori.

There is also a measure-theoretic result in every dimension $d\ge2$.
Str\"ombergsson and S\"odergren \cite[Proposition~1]{SS} proved that
for almost every covolume-one lattice $L$ with respect to invariant
probability measure, $E_L(z)$ has infinitely many zeros in
$\operatorname{Re} z>d/2$. Applying the functional equation gives infinitely many
nonreal zeros of $Z_{\mathbb R^d/L}(s)$ in $\operatorname{Re} s<0$ for those same
lattices. Thus the general failure of the half-plane bound on closed
manifolds follows from established results on Epstein zeta functions.
Section~\ref{sec:torus} locates simple zeros for a specified sequence
of metrics, uniformly in the height index.

\section{The projective spectrum and its continuation}\label{sec:series}

\subsection{Eigenvalues and poles}
For clarity we derive the multiplicity formula used throughout.
The Hopf projection from the unit $S^{2m+1}$ to $\mathbb{CP}^m$ is a
Riemannian submersion with geodesic circle fibers. Pullback identifies
the scalar Laplacian downstairs with the Laplacian on circle-invariant
functions upstairs. Indeed the horizontal gradient projects to the
gradient of the function and the vertical term in the trace of the
Hessian vanishes along a geodesic fiber. In the decomposition into
spherical harmonics, the circle acts on bidegree $(p,q)$ by
$e^{i(p-q)\theta}$. Thus only bidegrees $(k,k)$ contribute.
The eigenvalue in total degree $2k$ is $2k(2k+2m)$ by the polar
coordinate expression for the Euclidean Laplacian.

There are $\binom{k+m}{m}^2$ monomials of bidegree $(k,k)$.
In the inner product on polynomials in $z,\bar z$ making the monomials
orthogonal with squared norms $\alpha!\beta!$ for $z^\alpha\bar z^\beta$,
multiplication by $|z|^2$ has adjoint $\sum_j\partial_{z_j}\partial_{\bar z_j}$.
Since multiplication is injective, the harmonic subspace has codimension
$\binom{k+m-1}{m}^2$ for $k\ge1$. This recovers the classical spectrum
\cite{Ikeda}. In particular,
\begin{equation}\label{eq:spec}
 P_m(s)=\sum_{k=1}^\infty \frac{d_{m,k}}{[k(k+m)]^{s/2}},
 \qquad d_{m,k}=\frac{2k+m}{m!(m-1)!}\prod_{h=1}^{m-1}(k+h)^2 .
\end{equation}
The abscissa of absolute convergence is $d=2m$. Put
\[
 a=m/2,\quad x=k+a,\quad C_m=\frac{2}{m!(m-1)!},\quad
 q_m=\begin{cases}1&m\ \text{even},\\1/2&m\ \text{odd}.\end{cases}
\]
Pairing $h$ with $m-h$ gives two useful forms of the multiplicity,
\begin{align*}
 d_{m,k}&=C_m x\prod_{h=1}^{m-1}(x^2-(a-h)^2)
       =C_m x^{d-1}\sum_{\ell=0}^{m-1}c_\ell x^{-2\ell},\qquad c_0=1,\\
 d_{m,k}&=(2k+m)g_m(k(k+m)),\qquad
 g_m(y)=\frac{\prod_{h=1}^{m-1}(y+h(m-h))}{m!(m-1)!}.
\end{align*}
The first gives $0<d_{m,k}\le C_m x^{d-1}$. The second makes the residues transparent.

The polynomial $Q_m$ on p.~6 of the preprint version of
\cite{Spreafico} has prefactor $m/[(m-1)!]^2$ multiplying
$(2k+m)\prod_{h=1}^{m-1}(k+h)^2$. This gives $m^2 d_{m,k}$.
Such a constant leaves the zeros and poles unchanged but scales every
residue. We use $d_{m,k}$ from~\eqref{eq:spec} throughout.

\begin{proposition}[Poles and residues]\label{prop:poles}
The poles of $P_m$ are exactly $2,4,\ldots,2m$, all simple. At $s=2j$
the residue is twice the coefficient of $y^{j-1}$ in $g_m(y)$ and is positive.
\end{proposition}
\begin{proof}
Set $v=s/2$ and extend $d_{m,k}$ to a polynomial in the real variable $u$.
Euler--Maclaurin summation from $u=1$ shows that the difference between
the series and the integral of its summand extends to an entire function of
$v$. Indeed the derivative of order $2h$ of the summand is
$O(u^{2m-1-2\operatorname{Re} v-2h})$, locally uniformly in $v$, by differentiation
of $u^{-v}(u+m)^{-v}$ and the polynomial. Each endpoint term at one
is entire, the terms at infinity vanish in the original half-plane,
and the remainder is holomorphic for $\operatorname{Re} v>m-h$. We can take $h$
arbitrarily large. With $y=u(u+m)$ the integral becomes
\[
 \int_{m+1}^\infty g_m(y)y^{-v}\,dy
 =\sum_{j=1}^m [y^{j-1}]g_m(y)\,\frac{(m+1)^{j-v}}{v-j}.
\]
Since all these coefficients are positive and $(v-j)^{-1}=2/(s-2j)$,
the conclusion follows.
\end{proof}

\subsection{Two summation formulas}
For $K\ge1$ an integer let $X=K+a$. With $(z)_j=z(z+1)\cdots(z+j-1)$,
$(z)_0=1$, the centered expansion is
\begin{align}
 \frac{P_m(s)}{C_m}
 &=\sum_{1\le k<K}\frac{d_{m,k}}{C_m}[k(k+m)]^{-s/2}\notag\\
 &\quad+\sum_{\ell=0}^{m-1}c_\ell\sum_{j\ge0}
 \frac{(s/2)_j a^{2j}}{j!}\zeta(s+1-d+2j+2\ell,X).
 \label{eq:expand}
\end{align}
Here $\zeta(w,X)$ continues $\sum_{r\ge0}(X+r)^{-w}$ from $\operatorname{Re} w>1$.
Expand $(1-a^2/x^2)^{-s/2}$ for $x\ge X$ and interchange absolutely
convergent sums for $\operatorname{Re} s>d$. On a compact set of $s$ the ratio
$(s/2)_j/j!$ has polynomial growth, since the factor with index
$r$ is bounded by $1+O(1/r)$ for $1\le r\le j$. The Hurwitz factors are
$O(X^{-2j})$ for large $j$ by integral comparison. Thus $a<X$
gives normal convergence of the tail, and continuation justifies the
formula with limiting values at removable singularities.

We also use the half-step form of Abel--Plana summation,
\begin{equation}\label{eq:ap}
 \sum_{k=0}^\infty f(k+1/2)=\int_0^\infty f(y)\,dy+
 \frac1i\int_0^\infty\frac{f(it)-f(-it)}{e^{2\pi t}+1}\,dt.
\end{equation}
Here $f$ is holomorphic in a neighborhood of the closed right half-plane
and in our applications $f^{(j)}(z)=O((1+|z|)^{-1-\epsilon-j})$ there
for $j=0,1,2$ and some $\epsilon>0$. Apply ordinary Abel--Plana
summation \cite[\S2.10]{DLMF} to $f(z/2)$ and subtract the formula for
$f(z)$. The bounds justify taking the right endpoint to infinity.
The two endpoint terms at zero cancel. Rescaling the first correction
and using $2/(e^{4\pi t}-1)-1/(e^{2\pi t}-1)=-1/(e^{2\pi t}+1)$
gives \eqref{eq:ap}.

\section{Signs on the real axis}\label{sec:real}

\begin{theorem}\label{thm:sign}
For every $m\ge1$ the normalized zeta function satisfies
\[
 -1<P_m(0)<0,\qquad P_m(s)<0\quad(0\le s<2),\qquad
 (-1)^rP_m(-2r)>0\quad(r=1,2,\ldots).
\]
In particular $P_m(1/2)\ne0$. There is at least one real zero of odd
multiplicity in each of the intervals
\[
 (-2r-2,-2r)\quad(r\ge1),\qquad
 (2j,2j+2)\quad(1\le j<m).
\]
\end{theorem}

\subsection{An exact formula at the nonpositive even integers}
Write
\[
 Q(v)=\prod_{h=1}^{m-1}\bigl(v-(a-h)^2\bigr)
      =\sum_{\ell=0}^{m-1}p_\ell v^\ell,\qquad
 Q(v)(v-a^2)^r=\sum_{j=0}^{m-1+r} b_j v^j .
\]
For every integer $r\ge0$ we claim that
\begin{equation}\label{eq:cp-special}
 P_m(-2r)+\mathbf{1}_{r=0}
 = C_m\sum_{j=0}^{m-1+r} b_j\zeta(-2j-1,q_m)
   +\frac{C_m}{2}\int_0^{a^2} Q(v)(v-a^2)^r\,dv .
\end{equation}
In the centered binomial expansion the term for $p_\ell$ and binomial
index $i$ is
\[
 C_m p_\ell\,\frac{(s/2)_i}{i!}\,a^{2i}
           \zeta(s+2i-2\ell-1,a+1).
\]
At $s=-2r$ the terms with $i\le r$ combine by the finite binomial
theorem into the sum in \eqref{eq:cp-special} with $a+1$ in place of
$q_m$. Decreasing the shift to $q_m$ adds the values of
$C_m x Q(x^2)(x^2-a^2)^r$ at the lattice points from $q_m$ to $a$.
The factors of $Q$ annihilate every point below $a$, and the value
at $a$ is $\mathbf{1}_{r=0}$ since $C_maQ(a^2)=1$.

For $i>r$ the rising factorial vanishes. The only possible surviving term for
each $\ell$ has $i=r+\ell+1$, where the Hurwitz factor has a pole of
residue one. The derivative of $(s/2)_i$ there is
$(-1)^r r!\ell!/2$. Thus the contribution for this $\ell$ is
\[
 \frac{C_m p_\ell}{2}\,
 \frac{(-1)^r r!\ell!}{(r+\ell+1)!}\,a^{2(r+\ell+1)}
 =\frac{C_m p_\ell}{2}\int_0^{a^2} v^\ell(v-a^2)^r\,dv .
\]
Normal convergence of the tail justifies the evaluation and proves
\eqref{eq:cp-special}.

Pairing $h$ with $m-h$ shows that $Q(v)\ge0$ for $v\ge0$.
Every nonzero $b_j$ has sign $(-1)^{m-1+r-j}$, since all the roots
of $Q(v)(v-a^2)^r$ are nonnegative. The Bernoulli formula
$\zeta(-2j-1,q)=-B_{2j+2}(q)/(2j+2)$ and
$\zeta(z,1/2)=(2^z-1)\zeta(z)$ give
$\operatorname{sgn}\zeta(-2j-1,q_m)=(-1)^{m+j+1}$
\cite[\S\S24.4, 24.8, 25.11]{DLMF}. Thus both terms on the right
of \eqref{eq:cp-special} have sign $(-1)^r$. This proves the negative
even signs and the lower bound at zero. For example, direct substitution
gives
\[
 P_1(0)=-\frac23,\quad P_2(0)=-\frac{89}{120},\quad
 P_3(0)=-\frac{733}{945},\quad P_4(0)=-\frac{288857}{362880}.
\]

\paragraph{Comparison with heat trace signs.}
Write the full heat trace for the eigenvalues $k(k+m)$ as
$\sum_{j\ge0} A_j t^{j-m}$ asymptotically at zero. The Mellin relation
gives $A_{m+r}=(-1)^r(P_m(-2r)+\mathbf{1}_{r=0})/r!>0$.
Rescaling the metric preserves these signs. For even $m$ this differs
from the eventual sign $(-1)^{m-1}$ in the preprint version of
Gilkey and Miatello \cite[Definition~1.3 and Lemma~3.3]{GM}.
For example, at $m=2$ one has $Q(v)=v$ and $q_m=1$, so every
nonzero term of $(-1)^r$ times the right side of
\eqref{eq:cp-special} is positive for every $r$. This comparison
refers only to arXiv:1109.6228v1. Their Theorem~1.4 concerns
absolute values and is compatible with \eqref{eq:cp-special}.

\subsection{The real interval below the first pole}
We prove the remaining upper bound by moving an Abel--Plana contour.
Let $D(z)=C_m(z+a)Q((z+a)^2)$, so
\[
 D(-x)=(1-x/a)g(x)^2,\qquad
 g(x)=\prod_{h=1}^{m-1}(1-x/h)
     =\frac{\sin\pi x}{\pi}\,\mathrm B(x,m-x)\quad(0<x<m).
\]
Here $\mathrm B$ denotes the beta function. For $0<v<1$ we will use
\begin{align}
 \pi m^v P_m(2v)
   &=\operatorname{FP}\!\int_0^a
        x^{-1-v} w_v(x)g(x)\sin\pi(v+x)\,dx+\pi m^v E_v,\label{eq:cp-fp}\\
 w_v(x)&=x(1-x/a)\mathrm B(x,m-x)(1-x/m)^{-v},\notag\\
 E_v&=2\cos(\pi v)\int_0^\infty
 \frac{|D(-a+it)|(a^2+t^2)^{-v}}{e^{2\pi t}-(-1)^m}\,dt .\notag
\end{align}
The finite part means integrating from $\epsilon$ and subtracting
$\epsilon^{-v}\sin(\pi v)/v$ before taking the limit.

To verify the formula set $c=1/2$ and
$f(z)=D(z)\exp(-v(\operatorname{Log}z+\operatorname{Log}(z+m)))$
with principal logarithms. For real $v>m$, the half-step Abel--Plana
formula of Section~\ref{sec:series} gives
\[
 P_m(2v)=\int_c^\infty f(y)\,dy+
 2\operatorname{Re}\int_c^{c+i\infty}\frac{f(z)}{e^{-2\pi iz}-1}\,dz .
\]
Indeed $f$ is holomorphic on $\operatorname{Re} z\ge c$ and decays there as
$O(|z|^{2m-1-2v})$. The vertical term extends to an entire function
of $v$ by adding the reflected integral with $v$ unchanged. In the
first integral the substitution $Y=y(y+m)$ gives
$D(y)\,dy=C_m Q(Y+a^2)\,dY/2$. Integrate each monomial times
$Y^{-v}$ to continue meromorphically. For real $v<0$ the result is
$-\int_0^c f(y)\,dy$.

For such $v$ move the upper contour to $\operatorname{Re} z=-a$, including the
segment from $c$ to $-a$ along the upper bank. The horizontal edge at
large height contributes zero in the limit by exponential decay.
The indentation at zero contributes $O(\epsilon^{-v})$. At each
negative integer $-h$ with $1\le h\le a$ the logarithms from above
extend locally, and $D$ has a zero of order at least two canceling
the simple kernel pole. The part from $c$ to
zero cancels the continued first integral. At $z=-x+i0$ for $0<x<a$,
the power has phase $e^{-i\pi v}$ and the kernel equals
$-(1+i\cot\pi x)/2$. Thus the real segment contributes
\[
 \int_0^a D(-x)[x(m-x)]^{-v}
      \bigl(\cos\pi v+\cot(\pi x)\sin\pi v\bigr)\,dx .
\]
On the new vertical line $D(-a+it)=i(-1)^{m-1}|D(-a+it)|$ for $t>0$,
and the kernel there is $(-1)^m/(e^{2\pi t}-(-1)^m)$.
Including $dz=i\,dt$ gives $E_v$. When $m$ is even the pole at
$t=0$ is harmless since $D(-a+it)=O(t^3)$.
Substitution of the beta formula for one factor
of $g$ gives \eqref{eq:cp-fp} for $v<0$. Subtracting the value
$\sin(\pi v)$ of the numerator at zero leaves $O_K(x)$ uniformly
for $v$ in each compact set $K$. After multiplication by $x^{-1-v}$
the remainder therefore has a holomorphic integral for $\operatorname{Re} v<1$.
The vertical term $E_v$ is entire by exponential decay. The constant
term continues as $-a^{-v}\sin(\pi v)/v$ with a removable singularity
at zero. The identity theorem now gives the finite part for $0<v<1$.

We first bound the vertical integral. In increasing order the numbers
$|a-h|$, $1\le h<m$, have $j$th entry at most $j/2$. Hence the
product for $\sinh$ gives
\[
 |D(-a+it)|\le \frac{2t}{m}\prod_{j=1}^{m-1}(1+t^2/j^2)
 \le\frac{2}{m\pi}\sinh(\pi t).
\]
Using $\sinh(\pi t)/(e^{2\pi t}-1)=e^{-\pi t}/2$ yields
\begin{equation}\label{eq:cp-vertical}
 \pi m^v |E_v|\le\frac{2}{m\pi}(4/m)^v|\cos\pi v|.
\end{equation}
Next $w_v(0)=1$ by continuity, and $w_v$ is positive and decreasing
on $(0,a)$. Indeed the monotonicity and recurrence of the digamma
function give
\[
 \frac{w_v'}{w_v}
 =\psi(x+1)-\psi(m-x)-\frac{1}{a-x}+\frac{v}{m-x}
 \le \frac{1+v}{m-x}-\frac{1}{a-x}<0.
\]
When $a>1$, we have $w_v(1)\le (m-2)/(m-1)^2\le1/4$.
For $j\le x\le j+1$ with $1\le j<a$, bounding the first $j$ factors
of $|g(x)|$ by $(j+1-h)/h$ and the others by $(h-j)/h$ gives
$|g(x)|\le\binom{m-1}{j}^{-1}\le1/(m-1)$. Thus the integral over
$1<x<a$, if present, has absolute value at most
$(a-1)/(4(m-1))<1/8$.

Put $b=1-v$ and $L=\cos(\pi v)$. On $0<x<\min(1,a)$ the factor
$w_v(x)g(x)$ lies between zero and one. The sine is nonpositive for
$b\le x\le1$. We may therefore bound the remaining integral above by
the finite part on $(0,b)$ with $w_vg$ replaced by one, extending the
positive interval if $a<b$. All majorants agree at zero with the
original numerator, so the same subtraction applies throughout.

For $1/2\le v<1$ the sine on $(0,b)$ is at most $\sin(\pi v)$.
The resulting finite part is at most
\[
 -\frac{\sin(\pi b)}{v}b^{-v}
 \le -2b^b/v\le -2e^{-1/e}.
\]
If $m=1$, then $E_v\le0$. For $m\ge2$, \eqref{eq:cp-vertical}
is at most $2/\pi$. Even after adding $1/8$ the bound is negative.

For $0<v\le1/2$ use the tangent line $\sin(\pi v)+\pi x L$ up to
$x=1/4$ and the constant one thereafter. Integrating and applying
$x^{-v}\le4^v$ on $[1/4,b]$ gives
\[
 \frac{\pi m^v}{4^v}P_m(2v)
 \le -\frac{\sin(\pi v)}{v}
 +\left(\frac{\pi}{4b}+\frac{2}{m\pi}\right)L
 +\log(4b)+\frac18 .
\]
Since $\tan(\pi v/2)\ge\pi v/2$, the first term is at most
$-\pi(1+L)/2$. The resulting expression is affine in $L\in[0,1]$.
At $L=0$ it is bounded above by $-\pi/2+\log4+1/8<0$.
At $L=1$ it is bounded above by
$-\pi/2+2/\pi+\log2+1/8<0$, since the maximum of
$\pi/(4b)+\log(4b)$ on $[1/2,1]$ is at $b=1/2$.
These uniform margins give the strict inequality at $v=0$ by
continuity as well.

Finally, the signs at successive negative even integers are opposite.
On each gap between consecutive positive poles, the values tend to
$+\infty$ at the left endpoint and $-\infty$ at the right endpoint
because the residues are positive. Real analyticity in each interval
therefore forces a zero of odd multiplicity. This completes the proof
of Theorem~\ref{thm:sign}.

\section{The positive real zeros}\label{sec:positive}

\begin{theorem}\label{thm:positive}
For $2\le m\le5$, the positive real zeros of $P_m$ consist of one
simple zero in each interval $(2j,2j+2)$, $1\le j<m$. In addition,
$P_m(0)<0$.
\end{theorem}

\begin{proof}
Put $p=1/2$, $\lambda(z)=z(z+m)$ and $L=\lambda(p)=(2m+1)/4$.
The polynomial extending the multiplicities satisfies
\[
 d_m(z)=(2z+m)g(\lambda(z)),\qquad
 g(y)=\frac{1}{m!(m-1)!}\prod_{h=1}^{m-1}\bigl(y+h(m-h)\bigr).
\]
Indeed, $\lambda(z)+h(m-h)=(z+h)(z+m-h)$.
Define $A=(m+1)/L$ and the positive coefficients $b_j$ by
\[
 \frac{g(Ly)}{g(L)}
   =\prod_{h=1}^{m-1}\frac{Ly+h(m-h)}{L+h(m-h)}
   =\sum_{j=1}^{m}b_j y^{j-1}.
\]
Our normalization is $F(v)=L^v P_m(2v)/(L g(L))$. We show that
$F$ decreases strictly on every component of $[0,m)$ away from
its poles and that $F(0)<0$.

For real $v>m$, apply half-step Abel--Plana summation to
$d_m(p+z)(\lambda(p+z)/L)^{-v}$ at $z=1/2,3/2,\ldots$.
The complex logarithm of the ratio is the sum of the principal
logarithms of $(p+z)/p$ and $(m+p+z)/(m+p)$. The summand is
holomorphic for $\operatorname{Re} z\ge0$ and decays there as
$O(|z|^{2m-1-2v})$. Substituting $y=\lambda(p+z)/L$ in the
continuum term gives
\begin{align*}
 F(v)&=\sum_{j=1}^{m}\frac{b_j}{v-j}+E(v),\\
 E(v)&=2A\int_0^\infty
 \frac{\operatorname{Im}\!\left[D(t)(\lambda(p+it)/L)^{-v}\right]}
 {e^{2\pi t}+1}\,dt,\qquad D(t)=\frac{d_m(p+it)}{d_m(p)}.
\end{align*}
Here $d_m(p)/(L g(L))=A$. To continue $E$ to complex $v$,
replace twice the imaginary part of the expression in brackets
by its value at $t$ minus its value at $-t$, divided by $i$.
The exponential denominator gives locally uniform convergence,
also after differentiation. Thus $E$ is entire and the displayed
formula holds for real $v$ away from the poles by continuation.

For $t\ge0$, $|\lambda(p+it)|\ge L$ and
\[
 \left|\log\frac{\lambda(p+it)}{L}\right|
 \le \left(\frac1p+\frac1{m+p}\right)t=A t
\]
by integrating the logarithmic derivative. Factoring $d_m$ gives
\[
 D(t)=\left(1+\frac{2it}{m+1}\right)
       \prod_{h=1}^{m-1}\left(1+\frac{2it}{2h+1}\right)^2 .
\]
Hence $|D(t)|\le B(t)$ by $\sqrt{1+y}\le 1+y/2$ for $y\ge0$, where
\[
 B(t)=\left(1+\frac{2t^2}{(m+1)^2}\right)
      \prod_{h=1}^{m-1}\left(1+\frac{4t^2}{(2h+1)^2}\right)
      =\sum_{r=0}^m B_r t^{2r}.
\]
The continuous argument of $D(t)$ starting at zero is bounded in
absolute value by $H t$, where
$H=2/(m+1)+\sum_{h=1}^{m-1}4/(2h+1)$, since $\arctan y\le y$
for $y\ge0$. Thus $|\operatorname{Im} D(t)|\le B(t)H t$.
Writing $I_r=\int_0^\infty t^{2r+1}/(e^{2\pi t}+1)\,dt$ gives
\[
 |E'(v)|\le U=2A^2\sum_{r=0}^m B_r I_r\quad(v\ge0),\qquad
 |E(0)|\le (H/A)\,U.
\]
Expanding the denominator in exponentials and integrating
termwise, justified by the convergent sum of absolute integrals,
gives
\[
 I_r=(1-2^{-2r-1})\frac{(2r+1)!\,\zeta(2r+2)}{(2\pi)^{2r+2}}.
\]
Euler's formula for even zeta values yields
\[
 (I_0,\ldots,I_5)=
 \left(\frac1{48},\frac7{1920},\frac{31}{16128},
       \frac{127}{61440},\frac{511}{135168},
       \frac{1414477}{134184960}\right).
\]

For $k<v<k+1$ with $0\le k<m$, the negative derivative of the
rational part of $F$ is at least
\[
 V_k=\sum_{j=1}^{m}\frac{b_j}{\max\{|j-k|,|j-k-1|\}^2}.
\]
The following rational bounds follow by multiplying the two
finite products for $b_j$ and $B_r$ and substituting the moments
above. Each entry in the last four columns is a strict bound.
\[
\begin{array}{c|c|c|c|c}
 m&\min_k V_k\text{ exceeds}&U\text{ below}&
 \sum_j b_j/j\text{ exceeds}&(H/A)U\text{ below}\\ \hline
 2&0.583&0.271&0.722&0.226\\
 3&0.433&0.249&0.605&0.287\\
 4&0.353&0.238&0.538&0.332\\
 5&0.268&0.230&0.494&0.367
\end{array}
\]
For example, for $m=2$ the coefficients are $b_1=4/9$, $b_2=5/9$,
and $B(t)=(1+2t^2/9)(1+4t^2/9)$. These give
$\min_k V_k=7/12$ and $U=38299/141750$.
In every row, $F'(v)\le -V_k+U<0$ throughout the gap and
$F(0)\le-\sum_j b_j/j+(H/A)U<0$. This excludes a zero in $(0,1)$.
In every other gap the positive residues force opposite infinite
limits, giving one simple zero. For $v>m$ the original series is
positive. Returning to $s=2v$ completes the proof.
\end{proof}

\section{Uniform comparison on the left}\label{sec:left}

Fix the complex dimension \(m\ge2\), and put \(d=2m\), \(a=m/2\),
\(C_m=2/(m!(m-1)!)\). Set \(q_m=1\) for even \(m\) and \(q_m=1/2\)
for odd \(m\). We use the comparison functions
\[
 F_m(s)=\zeta(s+1-d,q_m),\qquad G_m(s)=\frac{P_m(s)}{C_m F_m(s)}.
\]

\begin{theorem}\label{thm:left}
Uniformly for \(\operatorname{Re} s\le3/4\) and
\(\operatorname{dist}(s,\mathbb Z)\ge1/4\), as \(|s|\to\infty\),
\[
 G_m(s)=1+O_m\bigl(|s|^{-1/8}\bigr).
\]
In particular this holds on the left semicircles
\(|s-1/2|=2N+3\), \(N\) a positive integer. For every sufficiently
large integer \(h\), the disk \(|s+h|<1/4\) contains one simple real
zero of \(P_m\) if \(h\) is odd and no zeros if \(h\) is even.
Only finitely many nonreal zeros can satisfy \(\operatorname{Re} s\le3/4\).
\end{theorem}

\begin{proof}
Write \(D=d-s\), \(M=\operatorname{Re} D\), \(R=|D|\). Then
\(M\ge d-3/4\ge13/4\). The multiplicity at \(x=k+a\) satisfies
\[
 d_{m,k}=C_m x\prod_{r=1}^{m-1}(x+r-a)^2
 =C_m x^{d-1}\sum_{\ell=0}^{m-1}c_\ell x^{-2\ell},\qquad c_0=1,
\]
because the shifts \(r-a\) occur in opposite pairs, possibly with
one zero shift. The normalized eigenvalue is \(x^2-a^2\).

\paragraph{A cutoff on the spectral lattice.}
Let \(X\) be the largest point of \(q_m+\mathbb Z_{\ge0}\) at most
\(\sqrt R\). For large \(R\), \(X>a+1\) and
\(\sqrt R/2\le X\le\sqrt R\). Take
\[
 J=\lceil M/2\rceil+1,\qquad h_j(s)=\frac{(s/2)_j a^{2j}}{j!},
\]
where \((z)_j\) is the rising factorial. Since \(J\le R/2+2\),
\(|h_j(s)|\le(A_m R)^j/j!\) for \(0\le j\le J\) and a constant
\(A_m\) depending only on \(m\). In particular
\[
 \sum_{j=0}^{J}|h_j(s)|X^{-2j}\le e^{4A_m}.
\]
For \(x\ge X\) expand \((1-a^2/x^2)^{-s/2}\) in powers of \(x^{-2}\)
through degree \(J-1\). Its remainder is
\[
 h_J(s)x^{-2J}\,J\int_0^1(1-v)^{J-1}
                (1-va^2/x^2)^{-s/2-J}\,dv .
\]
First continue the resulting series with \(X,J\) held fixed.
The remainder after multiplication by \(d_{m,k}x^{-s}\) is locally
\(O(x^{M-1-2J})\), giving normal convergence for \(M<2J\).
At the chosen point, \(2\le2J-M<4\), so the integral including
its factor \(J\) is \(O_m(1)\). The summed error is
\(O_m(|h_J|X^{M-2J})=O_m(X^M)\) by integral comparison.
The original terms with \(x<X\) are also \(O_m(X^M)\) in total,
since each is \(O_m(x^{M-1})\) for \(\operatorname{Re} s\le3/4\). In fact the
additional factor \((1-a^2/x^2)^{-\operatorname{Re} s/2}\) is at most
\((1-a^2/(a+1)^2)^{-3/8}\). Thus
\[
 \frac{P_m(s)}{C_m}=
 \sum_{\ell=0}^{m-1}\sum_{j=0}^{J-1}
 c_\ell h_j(s)\zeta(1-D+p,X)+O_m(X^M),
 \qquad p=2j+2\ell .
\]
The expansion before estimation also proves regularity at all
nonpositive integers. A possible pole requires \(s=d-p=-2b\)
for some integer \(b\ge0\), hence \(j=m+b-\ell\ge b+1\),
and the factor \((s/2)_j\) cancels the simple pole.

\paragraph{Bounds for the shifted tails.}
Write \(u=M-p\), \(w=1-D+p\). If \(u<3/2\), then
\(\operatorname{Re} w>-1/2\), \(|w-1|\ge1/4\), and \(|w|=O_m(R)\).
Euler--Maclaurin summation through \(B_2\) gives
\[
 \zeta(w,X)=\frac{X^{1-w}}{w-1}+\frac{X^{-w}}2+
 \frac{wX^{-w-1}}{12}+E,\qquad
 |E|\le\frac{|w(w+1)|X^{u-2}}{12(2-u)} .
\]
Indeed \(\sup_{0\le v\le1}|B_2(v)|=1/6\), and the remainder
integrates the second derivative of \(y^{-w}\) from \(X\) to infinity.
Hence \(|\zeta(w,X)|\ll_m R X^u\), since \(X^2\ge R/4\).
For \(u\ge3/2\) subtract the initial lattice points to obtain
\[
 \zeta(w,X)=F_m(s+p)-
 \sum_{\substack{x\in q_m+\mathbb Z_{\ge0}\\ x<X}}x^{D-p-1}
 =F_m(s+p)+O(X^u).
\]
The latter bound follows by counting the terms and using \(u-1>0\).
As \(X^u=X^M X^{-2j-2\ell}\), our bound on the weighted sum of
the \(|h_j|\) shows that the total error thus far is
\(O_m(R X^M)=O_m(R^{1+M/2})\).

\paragraph{Comparison with the complete zeta function.}
Write \(Q(w)=1\) for even \(m\) and \(Q(w)=2^w-1\) for odd \(m\).
The functional equation \cite{Titch} gives
\[
 F_m(s)=2Q(1-D)(2\pi)^{-D}\Gamma(D)\cos(\pi D/2)\zeta(D).
\]
The Euler product bounds \(|\zeta(D)|\) away from zero uniformly
for \(M\ge13/4\), and \(|Q(1-D)|\ge1-2^{1-M}\).
With \(v=\operatorname{Im} D\), the distance condition and
\(|\cos(\pi D/2)|^2=\cos^2(\pi M/2)+\sinh^2(\pi v/2)\)
give \(|\cos(\pi D/2)|\gg e^{\pi|v|/2}\).
Uniform Stirling estimates in \(|\arg D|\le\pi/2\)
give \(|\Gamma(D)|\gg R^{M-1/2}e^{-M-v\arg D}\). Consequently
\[
 |F_m(s)|\gg (2\pi e)^{-M}R^{M-1/2}.
\]
The relative error from the preceding paragraph is at most a constant
depending on \(m\) times \((2\pi e)^M R^{3/2-M/2}\).
Once \(\sqrt R>2\pi e\) this decreases in \(M\), giving
\(O_m(R^{-1/8})\) by \(M\ge13/4\).

The unshifted term has coefficient one. For each remaining \(p>0\)
with \(M-p\ge3/2\), applying the functional equation again cancels
the cosine up to sign because \(p\) is even. Both \(|Q(1-D+p)|\)
and \(|\zeta(D-p)|\) are bounded. For \(1\le r\le p\),
\(|D-r|\ge R-r\ge R(1-r/M)\), so
\[
 \prod_{r=1}^p|D-r|\ge R^p\frac{p!}{(p+1)^p}\ge(R/(2e))^p.
\]
Here \(M\ge p+1\) and \(p!\ge(p/e)^p\).
The gamma recurrence now yields
\[
 \left|\frac{F_m(s+p)}{F_m(s)}\right|\ll (4\pi e/R)^p.
\]
After multiplication by \(|c_\ell h_j|\) these bounds sum to
\(O_m(R^{-1})\). Indeed, for \(\ell=0\) the sum over \(j\ge1\)
is bounded up to a constant by \(\exp(A_m(4\pi e)^2/R)-1\), and
each \(\ell\ge1\) contributes \(O_m(R^{-2\ell})\).
This proves the estimate since \(R\sim |s|\) for fixed \(m\).

\paragraph{Semicircles and integer disks.}
On the stated semicircle, every integer \(r\) satisfies
\[
 |s-r|\ge\bigl|2N+3-|r-1/2|\bigr|\ge1/2.
\]
On each circle \(|s+h|=1/4\) for large positive integers \(h\),
the comparison gives \(|P_m-C_m F_m|<|C_m F_m|\).
Both functions are holomorphic throughout the disk by the expansion
above and the pole set of the Hurwitz zeta function.
The only zeros of \(F_m\) there can come from the cosine. Since
\(d\) is even, there is one simple zero if \(h\) is odd and none
otherwise. Rouch\'e's theorem gives the same count for \(P_m\).
Conjugation forces a unique zero to be real. Away from the disks
the comparison excludes all zeros sufficiently far out in the
specified half-plane. Only finitely many zeros remain in a compact
set by meromorphicity.
\end{proof}

\section{An explicit bound at large height}\label{sec:high}

The comparison theorem closes the far semicircles but does not specify
where to stop computing on the line. We now give explicit cutoffs.

\begin{lemma}\label{lem:high}
Let $T_2=T_3=T_4=256$ and $T_5=512$. For $2\le m\le5$,
\[
 |G_m(1/2+it)-1|<0.77\qquad (|t|\ge T_m).
\]
\end{lemma}
\begin{proof}
Take $t\ge T_m$ by conjugation, $s=1/2+it$. We first record two
elementary bounds. For an integer $p\ge1$, put
$\epsilon_p=0$ for even $m$ and $\epsilon_p=2^{1/2-p}$ for odd $m$.
If $1\le p\le d-1$, then
\begin{equation}\label{eq:bounds}
 \frac{(7t/44)^p(1-\epsilon_p)}{1+1/(p-1/2)}
 \le |\zeta(s-p,q_m)|
 \le (1.02t/6)^p(1+\epsilon_p)\left(1+\frac1{p-1/2}\right).
\end{equation}
Indeed, the Riemann functional equation gives
\[
 |\zeta(s-p)|=(2\pi)^{-p}|\zeta(1-s+p)|
 \prod_{r=1}^p |r-s|.
\]
To see the exact constant, use $|\Gamma(1/2-it)|^2=\pi/\cosh(\pi t)$,
the gamma recurrence, and
$|\sin(\pi(s-p)/2)|^2=\cosh(\pi t)/2$.
Each factor $|r-s|$ is between $t$ and $1.02t$ because $p\le9$.
Both the zeta function at $1-s+p$ and its reciprocal have modulus
at most $\zeta(p+1/2)\le1+1/(p-1/2)$ by absolute convergence.
For $q_m=1/2$ the extra factor $2^{s-p}-1$ has modulus between
$1-\epsilon_p$ and $1+\epsilon_p$. Now use $6<2\pi<44/7$.
Denote the left and right bounds in \eqref{eq:bounds} by
$L_p(t)$ and $U_p(t)$, respectively.

Choose $K$ from Table~\ref{tab:tail} and set $X=K+a$. Retain in
\eqref{eq:expand} the terms with $h=j+\ell<m$. Their coefficients
and upper bounds are
\[
 e_h(s)=\sum_{\ell=0}^{\min(h,m-1)} c_\ell
        \frac{(s/2)_{h-\ell}a^{2(h-\ell)}}{(h-\ell)!},
 \qquad
 B_h(t)=\sum_{\ell=0}^{\min(h,m-1)}|c_\ell|
         \frac{(0.51\,t a^2)^{h-\ell}}{(h-\ell)!}.
\]
For $h\le m$, $|e_h(s)|\le B_h(t)$ since $|s/2+r|\le0.51t$
for $0\le r<m$. In particular $e_0=1$. Completing each retained
Hurwitz tail to shift $q_m$ gives the leading term $F_m(s)$. We
bound the other contributions to $P_m(s)/C_m-F_m(s)$ separately.

\begin{enumerate}
\item The terms with $1\le k<K$ in the original sum have modulus in
total at most
\[
 A=(1-a^2/(a+1)^2)^{-1/4}\frac{X^{d-1/2}}{d-1/2}.
\]
Use $d_{m,k}/C_m\le x^{d-1}$ and bound the sum of the increasing
powers $x^{d-3/2}$ by integrating on the intervals $[x,x+1]$.
\item The finite sums subtracted in completing the Hurwitz tails
are bounded by
\[
 B=\sum_{h=0}^{m-1} B_h(t)\frac{X^{d-1/2-2h}}{d-1/2-2h}.
\]
The exponents $d-3/2-2h$ are at least $1/2$, so the same integral
comparison applies on the lattice of shift $q_m$.
\item The combined Taylor remainder for $x\ge X$ is bounded by
\[
 C=B_m(t)(1-a^2/X^2)^{-m-1/4}\frac{2}{\sqrt{X-1}}.
\]
Indeed, in the term with index $\ell$ take the first omitted
binomial index $J=m-\ell$. The integral remainder in the proof
of Theorem~\ref{thm:left} contributes at most
$(1-a^2/X^2)^{-J-1/4}$ times the absolute first omitted term.
After summing over $\ell$ the common power of $x$ is
$d-3/2-2m=-3/2$. Integrate $y^{-3/2}$ from $X-1$ to infinity.
This remainder series is locally normally convergent for $\operatorname{Re} s>0$,
which justifies the split on our line.
\item The completed terms other than $F_m$ are bounded by
\[
 D_*=\sum_{h=1}^{m-1}B_h(t)U_{d-1-2h}(t)
\]
by \eqref{eq:bounds}.
\end{enumerate}

Consequently $|G_m-1|\le(A+B+C+D_*)/L_{d-1}(t)$. In each numerator
the powers of $t$ have nonnegative coefficients and degree at most
$d-2$, whereas the denominator is a constant times $t^{d-1}$.
It suffices to evaluate the bounds at $T_m$. The entries are strict
upper bounds obtained by substitution. The short program
\texttt{high.py} checks them with outward rounding.

\begin{table}[htbp]\centering
\caption{Upper bounds at the cutoff, each divided by $L_{d-1}(T_m)$.}
\label{tab:tail}
\smallskip
\begin{tabular}{rrr|rrrr|r}
$m$&$T_m$&$K$&$A/L$&$B/L$&$C/L$&$D_*/L$&Sum\\ \hline
2&256&6&.006&.039&.152&.354&.551\\
3&256&8&.001&.013&.037&.567&.618\\
4&256&9&.001&.006&.015&.739&.761\\
5&512&14&.001&.001&.001&.581&.584
\end{tabular}
\end{table}
The largest of the four sums is $0.761$, which proves the lemma.
\end{proof}

\section{Certified winding numbers and the full zero count}\label{sec:wind}

Let $\Gamma_N$ be the positively oriented boundary of the left half-disk
\[
 \{s:\ \operatorname{Re} s\le1/2,\quad |s-1/2|\le 2N+3\}.
\]
We traverse the diameter upwards and the semicircle from top to bottom.
For a closed path $\gamma$ avoiding zero let $\operatorname{wind}(\gamma,0)$
denote its net change of argument divided by $2\pi$.

\begin{proposition}\label{prop:wind}
For $m=2,3,4,5$ the line $\operatorname{Re} s=1/2$ is free of zeros of $P_m$.
For all sufficiently large $N$ the quotient $G_m$ is finite and nonzero
on $\Gamma_N$ and
\[
 \operatorname{wind}(G_m\circ\Gamma_N,0)=-1 .
\]
\end{proposition}

\subsection{Enclosing the image of a vertical segment}
By Lemma~\ref{lem:high} the line beyond height $T_m$ and its reflection
map into the open right half-plane under $G_m$. Theorem~\ref{thm:left}
does the same for the closing semicircle for large $N$. Hence only a
bounded segment needs a computer-assisted proof.

We describe the complete test implemented in \texttt{wind.py}. Let
$s=1/2+it$, $D=d-s$, $X=K+a$, and define
\[
 U_X=X^{1-D}P_m(s)/C_m,\qquad V_X=X^{1-D}F_m(s),\qquad
 H_X(z)=X^z\zeta(z,X).
\]
All powers of positive reals use the real logarithm. For
$u_j=(s/2)_j(a/X)^{2j}/j!$, \eqref{eq:expand} gives
\begin{align*}
 U_X={}&\sum_{k=1}^{K-1}\frac{d_{m,k}}{C_m X^{d-1}}
   \exp\!\left(\frac{s}{2}\log\frac{X^2}{k(k+m)}\right)\\
 &+\sum_{j=0}^{J-1}\sum_{\ell=0}^{m-1}
 u_j c_\ell X^{-2\ell} H_X(1-D+2j+2\ell)+R_J .
\end{align*}
For $p=\operatorname{Re} s+2J-d+1>1$ and $\eta=(a/X)^2(1+|s|/(2J))<1$,
\begin{equation}\label{eq:error}
 |R_J|\le \frac{|u_J|}{1-\eta}\left(1+\frac{X}{p-1}\right).
\end{equation}
At each $x\ge X$, successive absolute binomial terms from index $J$
onward are related by a factor at most $\eta$. Retaining the original
multiplicity product, which after division by $C_m x^{d-1}$ is in
$(0,1]$, bounds the sum of first omitted terms by
$|u_J|\sum_{r\ge0}(X/(X+r))^p$. The integral test now gives
\eqref{eq:error}.

The Euler--Maclaurin expansion used for each tail is
\begin{align*}
 H_X(z)&=\frac{X}{z-1}+\frac12+
 \sum_{j=1}^{M}\frac{B_{2j}}{(2j)!}\frac{(z)_{2j-1}}{X^{2j-1}}
 +E_M(z),\\
 |E_M(z)|&\le\frac{|B_{2M}|}{(2M)!}
     \frac{|(z)_{2M}|}{X^{2M-1}(\operatorname{Re} z+2M-1)}
 \qquad(\operatorname{Re} z+2M>1,\ z\ne1).
\end{align*}
Here $B_j$ are the Bernoulli numbers. The Fourier series of the
periodic Bernoulli polynomial bounds its modulus by $|B_{2M}|$
\cite[\S24.8]{DLMF}. Integration of $X^{\operatorname{Re} z}y^{-\operatorname{Re} z-2M}$
from $X$ to infinity gives the displayed error. Equal arguments
of $H_X$ are combined first. The code adds the sum of the absolute
weighted errors and \eqref{eq:error} to both component radii.

For the other factor we evaluate
\[
 \frac{V_X}{2X}=Q(1-D)\Gamma(D)\cos(\pi D/2)\zeta(D)
              \exp(-D\log(2\pi X)),
\]
where $Q(w)=1$ for even $m$ and $2^w-1$ for odd $m$, as in
Section~\ref{sec:left}. The actual quantity enclosed is
\[
 U_X\overline{(V_X/(2X))}=\frac{|V_X|^2}{2X}G_m(s).
\]
Its argument agrees with that of $G_m$. Here $\operatorname{Re} D=d-1/2>1$ is
a half-integer, so the cosine is nonzero, $|2^{1-D}|<1$, and the
Euler product excludes zeros of $\zeta(D)$. Thus $V_X\ne0$.

\subsection{From interval signs to an integer}
For each block $t_0\le t\le t_0+8$, $t_0=0,8,\ldots,T_m-8$, set
\[
 K=\max\{2,\lfloor(t_0+11)/4\rfloor-\lfloor m/2\rfloor\},
 \qquad J=2m+10,\qquad M=11.
\]
Changing $X$ between blocks multiplies the test quantity by a
positive number at each shared endpoint. A closed subinterval
is passed as a ball covering every ordinate in it. Acb uses
rectangular enclosures of complex values, with Arb real balls at
110 bits of working precision \cite{Arb}. The script checks the
hypotheses of both tail bounds on every subinterval. It also checks
that each enclosure of $z=1-D+2j+2\ell$ excludes the Hurwitz pole
at $1$. On the vertical line this follows from the half-integral
real part. The same formulas apply on the rectangles and small squares
below whenever these tests pass.

For a complex enclosure $W$ use the first index in the list
\[
 \begin{array}{c|cccc}
 i&0&1&2&3\\ \hline
 \text{test}&\operatorname{Re} W>0&\operatorname{Im} W>0&-\operatorname{Re} W>0&-\operatorname{Im} W>0
 \end{array}
\]
for which the inequality holds on the whole enclosure. If none
holds, bisect and process the halves in order. A nonfinite enclosure
cannot pass. If the test is still undecided at depth 35 the program
fails. Starting from integer multiples of eight below or equal to
512, every midpoint and half-width through this depth is exactly
representable in binary64. The other numerical operations use ball
arithmetic, including the gamma and zeta evaluations.

Each accepted image lies in an open half-plane with central
direction $i\pi/2$, where $i$ here denotes its integer index.
Consecutive half-planes contain a common endpoint of the image of
$G_m$, so their indices cannot be opposite. Let $\delta(i,j)$ be
the representative of $j-i$ modulo four in $\{-1,0,1\}$.
On each segment choose the argument within $\pi/2$ of its central
direction. Lifting successive central directions by
$\delta(i,j)\pi/2$ makes these choices continuous at shared endpoints,
since the two open angular intervals overlap there. Hence the winding
number is the cyclic sum of these increments in quarter turns, divided
by four.

If the upper list is $(i_1,\ldots,i_b)$, conjugation gives the lower
list $(-i_b,\ldots,-i_1)$ modulo four. Prepend the lower list to the
upper one and put a label zero at both ends for the remaining path.
The following are the results of the finite computation. The last
two columns include the reflected part and the closing path.
\begin{center}
\begin{tabular}{r|r|r|r|r}
$m$ & $T_m$ & Upper segments & $\sum\delta$ & Winding\\ \hline
2 & 256 & 5,167 & $-4$ & $-1$\\
3 & 256 & 5,668 & $-4$ & $-1$\\
4 & 256 & 6,433 & $-4$ & $-1$\\
5 & 512 & 15,674 & $-4$ & $-1$
\end{tabular}
\end{center}
Every segment passed a strict test. These signs exclude boundary
zeros and establish Proposition~\ref{prop:wind}.

\subsection{Exhaustion by real zeros}
\begin{proof}[Proof of Theorem~\ref{thm:main}]
In the closed half-plane $\operatorname{Re} s\le1/2$ both $P_m$ and $F_m$ are
holomorphic. The expression for $F_m$ in Section~\ref{sec:left}
shows that its only zeros there are the simple zeros of
$\cos(\pi(d-s)/2)$, namely $-1,-3,-5,\ldots$.
The closed half-disk bounded by $\Gamma_N$ meets the real axis
in $[-2N-5/2,1/2]$, which
contains the $N+1$ comparison zeros $-1,-3,\ldots,-2N-1$.
For all sufficiently large $N$, the argument principle gives
\[
 \#\{\text{zeros of }P_m\text{ inside }\Gamma_N\}
 =N+1+\operatorname{wind}(G_m\circ\Gamma_N,0)=N.
\]
Here all multiplicities are included. Common zeros of numerator
and denominator cause no difficulty because orders subtract.
Each interval $(-2r-2,-2r)$, $1\le r\le N$, is wholly inside the
half-disk. Theorem~\ref{thm:sign} supplies a real zero in each,
accounting for the full count. All must be simple. Exhaustion by
these half-disks gives the assertion on the left, including the
absence of real zeros in $[-2,0]$. Proposition~\ref{prop:wind}
excludes equality on the boundary. Theorem~\ref{thm:positive}
completes the positive real count.

Finally, Theorem~\ref{thm:left} leaves only finitely many nonreal
zeros with $\operatorname{Re}\rho\le3/4$. Take the minimum of $1/4$ and the
positive numbers $\operatorname{Re}\rho-1/2$ for that finite set. This is a
valid $\delta_m$.
\end{proof}

\clearpage
\subsection{Spectral zeta zeros on the complex projective plane}\label{sec:cp2}
\begin{figure}[H]
\centering
\definecolor{copper}{HTML}{A4441C}
\begin{tikzpicture}[x=2.73cm,y=.094cm,font=\small]
 \fill[muted!7] (0,0) rectangle (.5,100);
 \fill[copper!5] (4,0) rectangle (5,100);
 \foreach \y in {10,20,...,100}{
   \draw[muted!22,line width=.3pt] (0,\y)--(5,\y);
   \node[left=2pt,font=\footnotesize] at (0,\y) {$\y$};
 }
 \foreach \x in {1,2,3,5}{
   \draw[muted!18,line width=.3pt] (\x,0)--(\x,100);
 }
 \draw[accent,dash pattern=on 4pt off 2.5pt,line width=.8pt] (.5,0)--(.5,100);
 \draw[copper,dash pattern=on 1.2pt off 2pt,line width=.8pt] (4,0)--(4,100);
 \node[above=3pt,anchor=south west,inner xsep=0pt,accent] at (.5,100) {$\operatorname{Re} s=1/2$};
 \node[above=3pt,copper] at (4,100) {$\operatorname{Re} s=4$};
 \draw[ink,line width=.55pt] (0,100)--(0,0)--(5,0);
 \foreach \x in {0,1,2,3,4,5}{
   \draw[ink,line width=.45pt] (\x,0)--++(0,-2.5pt);
   \node[below=3pt,font=\footnotesize] at (\x,0) {$\x$};
 }
 \node[anchor=west] at (5.04,0) {$\operatorname{Re} s$};
 \node[anchor=south] at (0,102) {$\operatorname{Im} s$};
 \foreach \x in {2,4}{
   \draw[ink,line width=1.15pt,line cap=round] (\x,0) ++(-2.7pt,-2.7pt) --++(5.4pt,5.4pt)
                  (\x,0) ++(-2.7pt,2.7pt) --++(5.4pt,-5.4pt);
 }
 \node[above=3pt,accent] at (2.844698,0) {$2.84470$};
 \draw[accent!70,line width=.45pt] (2.42,19.75535)--(3.48850,19.75535);
 \node[anchor=east,inner xsep=3pt,accent] at (2.42,19.75535) {$3.48850+19.75535i$};
 \draw[copper!80,line width=.45pt] (2.42,43.86339)--(4.09473,43.86339);
 \node[anchor=east,inner xsep=3pt,copper] at (2.42,43.86339) {$4.09473+43.86339i$};
 \foreach \x/\y in {
    2.844698/0.000000, 3.488499/19.755348, 3.099630/28.178889,
    3.881586/33.523029, 2.731100/38.966799, 3.022506/47.754826,
    3.395544/51.898208, 3.322233/56.927617, 3.730348/58.710162,
    3.228809/63.553200, 3.124845/67.131445, 3.836874/69.957987,
    3.714289/73.760219, 2.757371/76.360510, 3.533541/80.549290,
    3.968978/83.041389, 2.887315/85.913384, 3.680177/88.971315,
    3.122116/92.683291, 3.441958/94.994493, 3.941092/97.671923
 }{\filldraw[fill=accent,draw=white,line width=.45pt] (\x,\y) circle[radius=2.65pt];}
 \filldraw[fill=copper,draw=white,line width=.45pt] (4.094731,43.863389) circle[radius=3pt];
\end{tikzpicture}
\caption{\small Zeros of $Z_{\mathbb{CP}^2}(s)$ in $0\le\operatorname{Re} s\le5$, $0\le\operatorname{Im} s\le100$.
Dots mark simple zeros and crosses mark the poles at $2$ and $4$.
The dashed line shows the conjectured boundary. The dotted line marks the
abscissa of absolute convergence. The other 21 nonreal zeros with $|\operatorname{Im} s|\le100$ are the complex conjugates of those shown.}
\label{fig:cp2}
\end{figure}
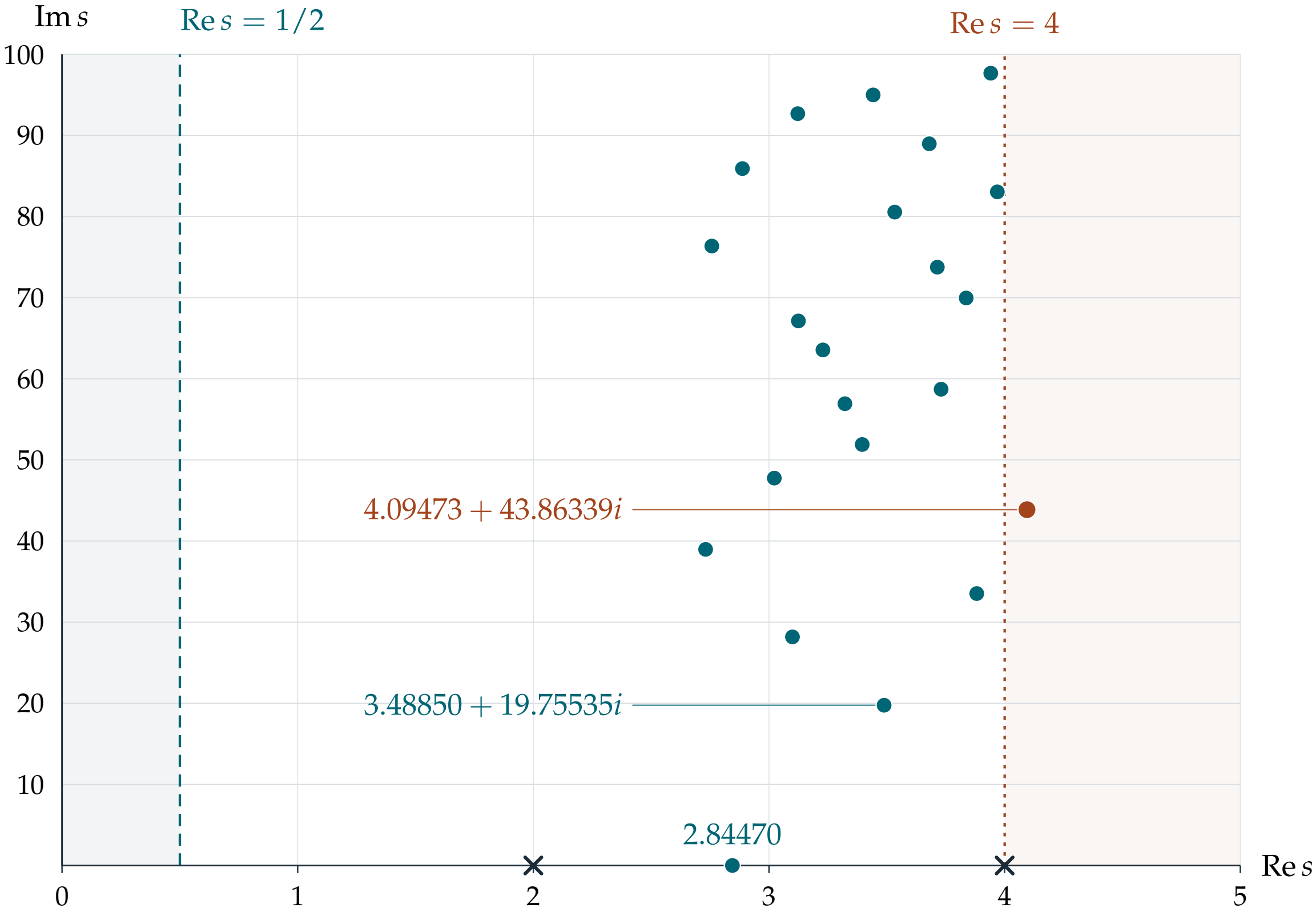

Figure~\ref{fig:cp2} shows all 21 zeros of $P_2$ with $0<\operatorname{Im} s\le100$.
The lowest is near $3.48850+19.75535i$. Only one of the 21 lies in
the half-plane of absolute convergence, at $s\approx4.09473+43.86339i$.
Theorem~\ref{thm:right} gives infinitely many there at unbounded heights.

\noindent\textbf{Verification of Figure~\ref{fig:cp2}.}
In~\eqref{eq:spec} set $n=k+1$, so the summands are $n^3(n^2-1)^{-s/2}$ for $n\ge2$.
At $\operatorname{Re} s=5$ the sum of the absolute values after the first term is at most
\[
 \frac{27}{8^{5/2}}+\frac{64}{15^{5/2}}+
 \left(\frac{25}{24}\right)^{5/2}
 \left(\frac{1}{25}+\int_5^\infty\frac{dx}{x^2}\right)
 <0.489<\frac{8}{3^{5/2}}.
\]
Each ratio to the first term decreases in modulus to the right. Thus
Theorem~\ref{thm:main} and this estimate confine all nonreal zeros to
$1/2<\operatorname{Re} s<5$.

On the counterclockwise rectangle $[1/2,5]+i[-100,100]$, \texttt{cp2.py}
tests $U_X e^{-i(\operatorname{Im} s)\log X}$, a positive multiple of $P_2$. Split the
upper vertical edges into blocks of height ten. On each block and the
top edge take $K=3+\lfloor t/4\rfloor$ with $t$ the largest ordinate,
$J=14$ and $M=13$. Conjugation and reversal complete the contour.
The winding is $41$. The two simple poles give a total of $43$ zeros.

With $K=35$, $J=15$ and $M=25$ the winding of $U_X=X^{s-3}P_2(s)$
is one around each of $22$ disjoint squares of half-side $10^{-8}$.
The centers are given to nine decimal places. The squares avoid the
poles, so each contains a simple zero. Conjugation forces the zero in
the square centered on the real axis to be real. These squares and
the $21$ reflected squares exhaust the count.

\clearpage
\section{Zeros in the half-plane of absolute convergence}\label{sec:right}
Although $P_m$ is positive on $(2m,\infty)$, cancellation occurs
arbitrarily close to the line $\operatorname{Re} s=2m$ on its right.

\begin{theorem}\label{thm:right}
For every $m\ge1$ and every $\epsilon>0$, the strip
$2m<\operatorname{Re} s<2m+\epsilon$ contains infinitely many nonreal zeros of
$P_m$.
\end{theorem}
\begin{proof}
We adapt the twist used for spheres in~\cite[Proposition~20.1]{XuXu}.
Approximating twisted Dirichlet series by vertical translates has
antecedents in \cite{DH,SW}.
Write $d=2m$ and $\sigma_1=d+\epsilon$. Choose an integer $K$ so
large that the first $K$ terms of \eqref{eq:spec} at $\sigma_1$
exceed the remaining tail. Put $L=K+m$. By Dirichlet's theorem
on arithmetic progressions choose a prime
$p>L$ with $p\equiv1\bmod 8L!$. Write $\chi$ for the Legendre
symbol modulo $p$. For a positive integer $b$ let
\[
 f(b)=\chi\bigl(b/p^{v_p(b)}\bigr),
\]
where $v_p(b)$ is the exponent of $p$ in $b$. This completely
multiplicative function takes values in $\{-1,1\}$. For odd primes
$q\le L$, quadratic reciprocity gives $\chi(q)=(p/q)=1$ in
Legendre-symbol notation, and $\chi(2)=1$ since $p\equiv1\bmod8$.
Hence $f(b)=1$ for $1\le b\le L$. It follows that
\[
 P_{m,f}(s)=\sum_{k\ge1}d_{m,k} f(k)f(k+m)[k(k+m)]^{-s/2}
\]
is positive at $\sigma_1$.

The mean of $f$ is zero. On integers of each fixed $p$-adic
valuation the unit residues are equidistributed, and the proportion
with valuation at least $r$ tends to $p^{-r}$. Thus the classes
$k\equiv0,-m\bmod p$ give zero contributions to the mean of
$f(k)f(k+m)$. On the first class the product is
$\chi(m)f(k/p)$, and on the other it is $\chi(-m)f((k+m)/p)$.
The remaining classes give
\[
 \lim_{Y\to\infty}\frac1Y\sum_{k\le Y}f(k)f(k+m)
 =\frac1p\sum_{x\bmod p}\chi(x(x+m))=-\frac1p.
\]
Indeed $y^2=x(x+m)$ over $\mathbb F_p$ has
$p+\sum_x\chi(x(x+m))$ solutions. It is equivalent to
$(2x+m-2y)(2x+m+2y)=m^2$. The affine change of coordinates to
the two factors has determinant $8$, a unit modulo $p$. There are $p-1$
choices of the first factor and each fixes the second.

For $0<h\le1$ the untwisted summand at $d+h$ equals
$C_m k^{-1-h}+O_m(k^{-2-h})$ by the leading coefficient in
\eqref{eq:spec}. Let $S(y)=\sum_{k\le y}f(k)f(k+m)$. Partial
summation gives
\[
 h P_{m,f}(d+h)=C_m h(1+h)\int_1^\infty S(y)y^{-2-h}\,dy+O_m(h)
 \longrightarrow -C_m/p .
\]
To justify the limit write $S(y)=-y/p+o(y)$ and split the integral
at a fixed point beyond which the error is at most an arbitrarily
small multiple of $y$. Hence $P_{m,f}$ is negative just to the
right of $d$ and has a real zero in $(d,\sigma_1)$.

The logarithms of any finite set of primes are rationally independent
by unique factorization. Kronecker's approximation theorem for
continuous time yields $t_j\to+\infty$ with
$q^{-it_j/2}\to f(q)$ for every prime $q$. Indeed use the first $j$
primes with accuracy $1/j$ and take $t_j>j$, since every forward
tail of a dense linear flow is dense. Complete multiplicativity
gives convergence at each positive integer. Absolute convergence
then gives $P_m(s+it_j)\to P_{m,f}(s)$ uniformly on compact subsets
of $\operatorname{Re} s>d$. The limit is nonzero at $\sigma_1$. A small closed
disk around the real zero, inside the strip and with zero-free
boundary, therefore contains a zero of every sufficiently late
translate by Rouch\'e's theorem. The resulting zeros of $P_m$
have unbounded heights.
\end{proof}

There is also a zero-free half-plane sufficiently far to the right.
After division by the first summand, every term of the remaining
series tends uniformly in the imaginary part to zero as $\operatorname{Re} s$
tends to infinity. The series of absolute values at a fixed
$\sigma_0>2m$ dominates these terms after normalization. The
triangle inequality proves the claim. Together with
Theorem~\ref{thm:left}, this places the real parts of all nonreal
zeros in a bounded interval for each fixed $m\ge2$.

\begin{corollary}\label{cor:rpright}
For $d=2,3$ and every $\epsilon>0$, the spectral zeta function of
$\mathbb{RP}^d$ has infinitely many nonreal zeros in $d<\operatorname{Re} s<d+\epsilon$.
In particular $b(\mathbb{RP}^d)\le d$.
\end{corollary}
\begin{proof}
Put $c=d-1$. The spectrum derived in Section~\ref{sec:projective}
gives the summands $4(k+c/4)^{d-1}[2k(2k+c)]^{-s/2}$ for $k\ge1$.
As in Theorem~\ref{thm:right}, take $K$ so the initial sum dominates
the tail at $d+\epsilon$. Choose $p$ and $f$ as there with $L=2K+c$.
The twist $f(2k)f(2k+c)$ is one for $k\le K$, so the twisted sum
$Z_f$ is positive at $d+\epsilon$.

The mean of the twist is $-1/p$. Indeed, on the two classes
$2k\equiv0,-c\bmod p$, the factor prime to $p$ is respectively
$\chi(c)$ or $\chi(-c)$. After dividing the other argument by $p$,
it runs through a progression of step two. Since $p$ is odd, this
progression is equidistributed modulo each $p^r$. Splitting by exact
valuation as above gives mean zero on each exceptional class. The
remaining classes contribute $p^{-1}\sum_{x\bmod p}\chi(x(x+c))=-1/p$
since $x=2k$ runs through all residues and $p\nmid c$.

At $s=d+h$, $0<h\le1$, the untwisted summand is
$2^{2-d-h}k^{-1-h}+O_d(k^{-2-h})$. Partial summation as above gives
$\lim_{h\downarrow0}h Z_f(d+h)=-2^{2-d}/p$. Thus $Z_f$ has a real
zero in the strip. The same prime approximations give
$[2k(2k+c)]^{-it_j/2}\to f(2k)f(2k+c)$ for each $k$. Absolute convergence
and Rouch\'e's theorem now transfer the zero to unbounded heights
as in Theorem~\ref{thm:right}.
\end{proof}

\clearpage
\section{Three projective spectra and their zero bounds}\label{sec:projective}
The antipodal quotient removes all odd spherical harmonics. We prove a gap above $1/2$ for both real projective spaces in Table~\ref{tab:sharp}. The same method gives a gap above $5/2$ for the complex projective plane.

\begin{theorem}[Projective bounds]\label{thm:projective}
For the standard metrics up to scale,
\[
 \boxed{\displaystyle \frac12<b(\mathbb{RP}^2)<0.769596,\qquad \frac12<b(\mathbb{RP}^3)\le3.}
\]
For the complex projective plane the infimum is attained and satisfies
\[
 \frac52<b(\mathbb{CP}^2)<2.667079165.
\]
\end{theorem}

\subsection{A common series}
For the next three sections $d$ denotes the real dimension. Let $a$ and $P$ be as in the first three columns below. Set $D=d-s$. For all three spaces we have
\begin{equation}\label{eq:three}
 P(s)=\sum_{k=1}^\infty x^{d-1}(x^2-a^2)^{-s/2},\qquad
 x=k+a,\qquad \operatorname{Re} s>d.
\end{equation}
We will compare $P$ with $H$ on $\operatorname{Re} s=\sigma$ and on large arcs to the left.
\begin{center}\small
\begin{tabular*}{.98\linewidth}{@{}l@{\extracolsep{\fill}}cccl@{}}
\toprule
Space & $a$ & $P(s)$ & $\sigma$ & $H(s)$\\
\midrule
$\mathbb{RP}^2$ & $1/4$ & $2^s Z_{\mathbb{RP}^2}(s)/4$ & $1/2$ & $2(2\pi)^{-D}\Gamma(D)\sin(\pi D/2)\beta(D)$\\[2pt]
$\mathbb{RP}^3$ & $1/2$ & $2^s Z_{\mathbb{RP}^3}(s)/4$ & $1/2$ & $\zeta(s-2,1/2)$\\[2pt]
$\mathbb{CP}^2$ & $1$ & $P_2(s)=2^s Z_{\mathbb{CP}^2}(s)$ & $5/2$ & $\zeta(s-3)$\\
\bottomrule
\end{tabular*}
\end{center}
Here $\beta(D)=\sum_{j\ge0}(-1)^j(2j+1)^{-D}$ is the Dirichlet beta function.
On the unit sphere, harmonics of degree $l$ have eigenvalue $l(l+d-1)$ and multiplicity $2l+1$ for $d=2$, $(l+1)^2$ for $d=3$. The covering map identifies functions on the quotient with antipodally invariant functions. Since the antipodal action in degree $l$ is $(-1)^l$, we keep precisely $l=2k$. The eigenvalue becomes $4(x^2-a^2)$ and the multiplicity becomes $4x^{d-1}$ with $a=(d-1)/4$. This proves the first two rows of~\eqref{eq:three}. For the last row use~\eqref{eq:spec}.

\subsection{Poles and signs on the real axis}\label{sec:psigns}
Expanding in $a^2/x^2$ gives
\begin{equation}\label{eq:phurwitz}
 P(s)=\sum_{j\ge0}\frac{(s/2)_j a^{2j}}{j!}\zeta(s+1-d+2j,1+a).
\end{equation}
The tail converges locally normally as in~\eqref{eq:expand}, since $a/(1+a)<1$.
Only the term with index $j$ can have a pole at $s=d-2j$. The residue is
$(s/2)_ja^{2j}/j!$ evaluated there. In even dimensions this leaves only the positive poles. For $d=3$ all residues are nonzero. At $s=-2r-1$ the index is $j=r+2$, and exactly $r+1$ of the factors of $(s/2)_j$ are negative. Thus the residues at consecutive negative poles have opposite signs.

For $r\ge1$, take the limit at $s=-2r$ in~\eqref{eq:phurwitz}. The terms $j\le r$ give the finite binomial expansion. For even $d$ the factor $s/2+r$ cancels the Hurwitz pole at $j=r+d/2$. Thus
\begin{align*}
 P(-2r)={}&\sum_{l=0}^r\binom rl(-a^2)^{r-l}\zeta(1-d-2l,a)\\
 &+\begin{cases}
 (-1)^r r!(d/2-1)!\,a^{2r+d}/(2(r+d/2)!),&d\text{ even},\\
 0,&d\text{ odd}.
 \end{cases}
\end{align*}
Replacing $1+a$ with $a$ in the finite sum adds $a^{d-1}(a^2-a^2)^r=0$.

For $d=2$ and $w=-1-2l$ the Bernoulli reflection and duplication formulas give
\[
 \zeta(w,1/4)=\zeta(w,3/4)=2^{w-1}(2^w-1)\zeta(w).
\]
The right side has sign $(-1)^l$ by the functional equation. The sign is the same for $\zeta(-3-2l)$ when $d=4$. Consequently $(-1)^rP(-2r)>0$ in both cases. There is at least one real zero in each $(-2r-2,-2r)$ for $r\ge1$.

For $d=3$ the special values in the sum vanish since $\zeta(-2-2l,1/2)=0$. In each interval between consecutive negative poles the signs just inside the endpoints agree, by the opposite signs of the residues. Hence the total real multiplicity in the interval is even. The negative even integer in that interval is a zero, so the total is at least two.

\subsection{A comparison on the closing arcs}\label{sec:projectarc}
Let $\mathcal C_N$ consist of the vertical diameter $\operatorname{Re} s=\sigma$, traversed upwards, and the left semicircle of radius $2N+\sigma+3/2$ centered at $\sigma$. Its left endpoint is $-2N-3/2$ for all three cases. For $d=3,4$ the functional equation gives
\[
 H(s)=2Q(1-D)(2\pi)^{-D}\Gamma(D)\cos(\pi D/2)\zeta(D),
\]
where $Q(w)=2^w-1$ for $d=3$ and $Q(w)=1$ for $d=4$.
Write $M=\operatorname{Re} D$, $R=|D|$ and $F(s)=\zeta(1-D,a)$.

\begin{lemma}\label{lem:sharpArc}
Uniformly for $M\ge5/4$ and $\operatorname{dist}(D,\mathbb Z)\ge1/4$,
\[
 P(s)=F(s)+o(|H(s)|)\qquad (R\to\infty).
\]
For all sufficiently large $N$, $P/H$ has positive real part on the semicircle of $\mathcal C_N$. There exists $\epsilon>0$ such that $P$ has no zeros at sufficiently large height in $\sigma\le\operatorname{Re} s\le\sigma+\epsilon$. For $d=4$ one can take $\epsilon=1/4$.
\end{lemma}
\begin{proof}
We refine the cutoff argument of Section~\ref{sec:left} to work at smaller values of $M$.

\paragraph{Expansion with a cutoff.}
Set $X=\sqrt R$, $J=\lceil M/2\rceil+2$, $h_j=(s/2)_j a^{2j}/j!$.
Then $|h_j|\le(CR)^j/j!$ for $j\le J$ with $C$ fixed. The terms with $x\le X$ contribute $O(X^M)$ since $|(1-a^2/x^2)^{-s/2}|$ is uniformly bounded. For $x>X$ expand $(1-a^2/x^2)^{-s/2}$ through order $J-1$. The integral remainder is bounded by
$|h_J|x^{-2J}(1-a^2/X^2)^{-d/2-3}$ since $4\le2J-M<6$. After multiplication by $x^{M-1}$ and summation, the bound is $O(|h_J|X^{M-2J})=O(R^{M/2})$, since $C^J/J!$ is bounded. The split is justified by continuation with $X,J$ fixed, since the remainder series is locally normally convergent for $M<2J$.

For a retained term put $u=M-2j$ and $w=1-D+2j$. If $u<-0.1$, direct summation gives $O(|h_j|X^u)$ for the tail by integral comparison. Otherwise complete the tail to $\zeta(w,a)$ and subtract the initial terms from $x=a$ through $X$. Their absolute sum before weighting is $O(X^{\max(u,0)}\log R)$, by summing $x^{-1}$ with $x^u$ bounded separately. For $u\ge-0.1$ we have $j+\max(u,0)/2\le M/2+0.05$. Summing with $\sum C^j/j!\le e^C$ bounds all these errors by $O(R^{M/2+0.05}\log R)$.

For $-0.1\le u\le1.1$ the complete factor is $O(R^{(u+0.1)/2})$.
At $\operatorname{Re}w=-0.1$ the Hurwitz Fourier formula and Stirling give a bound of order $(2+|\operatorname{Im}w|)^{0.6}$, and at $1.1$ absolute convergence gives a constant. For the interpolation, apply the maximum principle on expanding rectangles to
\[
 \frac{v-1}{v+1}\zeta(v,a)\exp((v-w)^2)(2+|\operatorname{Im}w|)^{(v-1.1)/2}.
\]
The factor $(v-1)/(v+1)$ removes the pole. On the left edge the Gaussian absorbs the power of $(2+|\operatorname{Im} v|)/(2+|\operatorname{Im} w|)\le1+|\operatorname{Im}(v-w)|$. The right edge is uniformly bounded. On the horizontal edges the Gaussian dominates the polynomial growth from Euler--Maclaurin for fixed $w$. Evaluating at $v=w$ gives the bound since $|w-1|\ge1/4$ and $2+|\operatorname{Im} w|\ll R$. Summation with $h_j$ gives $O(R^{M/2+0.05})$.

\paragraph{The main scale.}
For $u>1.1$ use the Hurwitz Fourier formula~\cite[\S25.11]{DLMF}. Its sine and cosine series are bounded by $\zeta(1.1)$. In $H$ the Euler products are uniformly bounded away from zero. The relevant trigonometric factor has modulus $\gg e^{\pi|\operatorname{Im}D|/2}$ by the distance condition. Gamma recurrence gives, for $j\ge1$,
\[
 \frac{|\zeta(w,a)|}{|H(s)|}\ll
 \frac{(2\pi)^{2j}}{\prod_{r=1}^{2j}|D-r|}
 \le(4\pi e/R)^{2j}\,O(1),
\]
since $|D-r|\ge R(1-r/M)$ and $(2j)!/(2j+1)^{2j}\ge(2e)^{-2j}$.
After multiplication by $|h_j|$, the sum relative to $|H|$ is bounded by a constant times $\exp(C(4\pi e)^2/R)-1=O(1/R)$. Stirling uniformly in the right half-plane gives
$|H|\gg (2\pi e)^{-M}R^{M-1/2}$. Thus the earlier errors divided by $|H|$ are
$O((2\pi e)^M R^{0.55-M/2}\log R)=o(1)$, uniformly for $M\ge5/4$. Indeed for $\sqrt R>2\pi e$ this majorant decreases in $M$ and at $M=5/4$ the exponent of $R$ is $-0.075$. The remaining term is $j=0$, giving the stated estimate.

\paragraph{Controlling the quotient.}
On the arc, if $|\operatorname{Im} D|\le\log R$, then $\operatorname{Re} D=d+2N+3/2+O((\log R)^2/R)$. For larger $|\operatorname{Im} D|$ the distance to the integers is immediate. Thus the comparison applies on the arc and $|\cot(\pi D/2)|\le1+o(1)$ there, using the half-integer estimate in the first range and exponential convergence of the modulus to one in the second.

For $d=3,4$, $F=H$, so $P/H$ tends to one on the arc and at large height in $\sigma\le\operatorname{Re} s\le\sigma+1/4$. For $d=2$, Section~\ref{sec:quarter} gives $F/H=1-\cot(\pi D/2)W$. For $M\ge\mu>1$, put $q_\mu=2^{-\mu}$. The maximum modulus principle on $|z|\le q_\mu$ and the Euler product for $\mathcal R$ in that section give
\[
 |W|\le q_\mu\,\frac{1+2q_\mu}{1+q_\mu}\,\mathcal R(\mu).
\]
Indeed $|(1-2z)/(1-z)|^2$ on the circle decreases with $\operatorname{Re} z$ because $2q_\mu^2<1$. At $\mu=3/2$ the bound is below $0.872$, giving $\operatorname{Re}(P/H)>0$ on the arc for large $N$. The right side is continuous for $\mu>1$, so it stays below one for some $\mu=3/2-\epsilon$ with $0<\epsilon<1/4$. The cotangent has modulus tending uniformly to one at large height, giving the asserted zero-free strip.
\end{proof}

\subsection{The interval calculations on the new lines}\label{sec:pline}
We use the winding rule of Section~\ref{sec:wind} on $\mathcal C_N$. With $X=K+a$ the normalized series for~\eqref{eq:three} takes the form
\begin{align*}
 U_X&=X^{1-D}P(s)\\
 &=\sum_{k=1}^{K-1}(x/X)^{d-1}\exp\!\left(\frac{s}{2}\log\frac{X^2}{x^2-a^2}\right)
 +\sum_{j=0}^{J-1}u_j H_X(1-D+2j)+R_J ,
\end{align*}
where $H_X(v)=X^v\zeta(v,X)$ and $u_j=(s/2)_j(a/X)^{2j}/j!$.
The proof of~\eqref{eq:error} applies verbatim because the multiplicity in~\eqref{eq:three} is exactly $x^{d-1}$. We use the Euler--Maclaurin enclosure of Section~\ref{sec:wind} for $H_X$, denoting its order by $M_0$. Each script checks the hypotheses of both error estimates on every tested interval. We enclose
\[
 U_X\overline{V_X}=2X|V_X|^2P/H,\qquad V_X=X^{-D}H(s)/2 .
\]
Thus the tested argument is unchanged at block boundaries even when $K$ changes. The upper list of half-plane labels gives the lower list by conjugation and reversal. Positive real part on the tails and the closing arc permits the remaining path to have label zero. We use 110-bit ball arithmetic for all three vertical windings.

\section{The real projective plane and three-space}\label{sec:rpbounds}
\subsection{The quarter shift for the real projective plane}\label{sec:quarter}
For $s=1/2+it$ we prove
\[
 \operatorname{Re}\frac{P(s)}{H(s)}>0\qquad (|t|\ge128).
\]
Here $D=2-s$ and $H(s)=2(2\pi)^{-D}\Gamma(D)\sin(\pi D/2)\beta(D)$,
where $\beta$ is the Dirichlet beta function. It suffices to take $t\ge128$.

\paragraph{A lower bound for the main term.}
Write $z=2^{-D}$, $q=2^{-3/2}$ and
\[
 \mathcal R(D)=\frac{(1-z)\zeta(D)}{\beta(D)}
     =\prod_{p\equiv3\bmod4}\frac{1+p^{-D}}{1-p^{-D}},\qquad
 W=\frac{z(1-2z)}{1-z}\mathcal R(D),\qquad R_0=\mathcal R(3/2).
\]
For $\operatorname{Re} D>1$ the Hurwitz Fourier expansion at $1/4$ has sine series
$\beta(D)$ and cosine series $-z(1-2z)\zeta(D)$, by separating the odd and even indices. Away from the zeros of $H$ this gives $F/H=1-\cot(\pi D/2)W$. Returning to $s=1/2+it$ and writing
$E=P(s)-\zeta(s-1,1/4)$, we have
\[
 \frac{P(s)}{H(s)}=1-\cot(\pi D/2)W+\frac{E}{H(s)}.
\]
Since $|\cot(\pi D/2)|=1$, the gamma recurrence and
$|\Gamma(1/2-it)|^2=\pi/\cosh(\pi t)$ give
\[
 \frac{|H(s)|}{|s|}=\frac{|\beta(D)|}{2\pi}
 \ge B_0:=\frac{(1+q)\zeta(3)}{2\pi\zeta(3/2)}.
\]
Indeed $|\beta(D)|\ge\prod_{p>2}(1+p^{-3/2})^{-1}
=(1+q)\zeta(3)/\zeta(3/2)$ by the Euler product over odd primes.
Maximizing $|(1-2z)/(1-z)|$ on $|z|=q$ at $z=-q$ gives
\[
 |W|\le A_0:=q\,\frac{1+2q}{1+q}R_0<0.872,\qquad
 B_0(1-A_0)>0.01278 .
\]
For these numerical bounds the script uses
$\beta(3/2)=(\zeta(3/2,1/4)-\zeta(3/2,3/4))/8$.

\paragraph{The numerator of the error.}
For $x=k+1/4$, $k\ge1$, put
$\ell_x=-\tfrac12\log(1-1/(16x^2))$ and $e_x=\exp(\ell_x/2)$.
Subtracting the leading term initially for $\operatorname{Re}s>2$ gives
\[
 E=-4^{s-1}+\sum_{k\ge1}x^{1-s}(\exp(s\ell_x)-1).
\]
This difference series converges locally normally in $\operatorname{Re}s>0$.
Let $E_N$ retain $-4^{s-1}$ and $1\le k\le N=80$. For $t\ge T$ set
\[
 b_x(T)=\min\{(1+e_x)/T,\,e_x\ell_x\},\qquad
 B_N=\frac{(1-1/(16N^2))^{-5/4}}{16\sqrt N}.
\]
The integral formula for $\exp(s\ell_x)-1$ gives
$|\exp(s\ell_x)-1|/|s|\le b_x(T)$. Since
$\ell_x\le(32x^2-2)^{-1}$ and
$\sum_{k>N}x^{-3/2}\le2/\sqrt N$, we have
\[
 \frac{|E-E_N|}{|s|}\le B_N,\qquad
 \frac{|E|}{|s|}\le K(T):=\frac1{2T}+
             \sum_{k=1}^N\sqrt{x}\, b_x(T)+B_N.
\]
The script \texttt{rphigh.py} verifies $K(2^{17})<0.01242$. Together with $B_0(1-A_0)>0.01278$, this proves the claim for $t\ge2^{17}$.

\paragraph{The intermediate range.}
For the remaining intervals $[T,2T]$, $T=2^7,\ldots,2^{16}$ in powers
of two, the script \texttt{rphigh.py} sharpens the Euler bounds.
Put $v_p=p^{-D}$, $u_p=p^{-3/2}$, and
\[
 \mathcal A=\{3,7,11,19,23,31,43,47\},\qquad
 \mathcal B=\{5,13,17,29,37,41,53,61,73,89,97\}.
\]
For $\mathcal S=\mathcal A$ or $\mathcal A\cup\mathcal B$ define
\[
 B_{\mathcal S}=B_0\prod_{p\in\mathcal S}
 \frac{1+u_p}{|1-\chi_4(p)v_p|},\qquad
 W_*=\frac{z(1-2z)}{1-z}\prod_{p\in\mathcal A}\frac{1+v_p}{1-v_p},
 \qquad R_*=R_0\prod_{p\in\mathcal A}\frac{1-u_p}{1+u_p},
\]
where $\chi_4$ is the nonprincipal character modulo four.
By the Euler products $|H|/|s|\ge B_{\mathcal S}$ and
$|W-W_*|\le |W_*|(R_*-1)$, the latter by expanding the omitted
factors in series with nonnegative coefficients. The following expressions bound $\operatorname{Re}(1-\cot(\pi D/2)W)$ from below,
\[
 1-|W_*|R_* ,\qquad
 1+\operatorname{Im} W_*-|W_*|(R_*-1)-10^{-25}.
\]
The second uses $|\cot(\pi D/2)-i|\le 2/(e^{\pi t}-1)$ and $|W|<1$.
A positive lower bound from either expression multiplied by the
corresponding $B_{\mathcal S}$ suffices if it exceeds $|E|/|s|$.
The first test takes $\mathcal S=\mathcal A$ and uses
$|1\pm v_p|^2=1+u_p^2\pm2u_p\cos(t\log p)$. The lower cosine endpoint
at $2$ maximizes $|(1-2z)/(1-z)|$, and the upper endpoints at the
primes in $\mathcal A$ maximize the corresponding factors of $|W_*|$
and minimize $B_{\mathcal A}$. For the second test, used only below
$1024$, take $\mathcal S=\mathcal A\cup\mathcal B$ and use complex
balls for $W_*$.

On a subinterval with midpoint $t_0$ and half-width $h$, use $K(T)$
or the sharper bound
\[
 \frac{|E|}{|s|}\le
 \left|\frac{E_N}{s}\right|_{t=t_0}+B_N+hV(T),\quad
 V(T)=\frac{\log 4+1/T}{2T}\!+\!
 \sum_{k=1}^N\sqrt{x}\left[b_x(T)(\log x+1/T)+\frac{e_x\ell_x}{T}\right].
\]
Indeed $V(T)$ bounds the modulus of the derivative of $E_N/s$ with
respect to $t$, by the product rule. Bisection with 90-bit ball arithmetic
gives $91\,092$ accepted intervals covering $[128,2^{17}]$.
All block endpoints are powers of two. The smallest half-width tested
is no smaller than $2^{-19}$, so the subdivision endpoints and midpoints
through height $2^{17}$ are exact in binary64. An inconclusive test at
half-width below $2^{-18}$ stops the program.

\subsection{The finite winding for the real projective plane}
For $t_0=0,4,\ldots,124$ use $K=2+t_0/4$, $X=K+1/4$, $J=M_0=12$ on
$[t_0,t_0+4]$. The files \texttt{rpmod.py} and \texttt{rpwind.py}
enclose $U_X=X^{s-1}P(s)$ by the normalized Hurwitz expansion and test
$U_X\overline{V_X}$, with
\[
 V_X=(2\pi X)^{-D}\Gamma(D)\sin(\pi D/2)\beta(D)
     =\tfrac12 X^{-D}H(s).
\]
Thus $U_X\overline{V_X}=2X|V_X|^2P/H$, so the argument is unchanged,
including where $K$ changes. For $\beta(D)$ use the terms
$(-1)^j(2j+1)^{-D}$, $0\le j<32$. The discarded series is bounded
in modulus by
\[
 \sum_{j\ge32}(2j+1)^{-3/2}\le
 \int_{31}^{\infty}(2u+1)^{-3/2}\,du=63^{-1/2}.
\]
At 110 bits the open half-plane tests accept $4294$ upper subsegments.
Conjugation and reversal supply the lower subsegments. Closing in the
open right half-plane gives a sum of $-4$ quarter turns, hence winding
number $-1$. In particular the entire vertical line is zero-free.

\subsection{The vertical line for real projective three-space}
Now $d=3$, $a=1/2$, $\sigma=1/2$ and $H(s)=\zeta(s-2,1/2)$. For $t_0=0,8,\ldots,504$ use $K=\lfloor(t_0+11)/4\rfloor$, $J=13$, $M_0=11$ on $[t_0,t_0+8]$. In the test of Section~\ref{sec:pline} we evaluate
\[
 V_X=(2^{1-D}-1)(2\pi X)^{-D}\Gamma(D)\cos(\pi D/2)\zeta(D).
\]
The script \texttt{rp3.py} accepts $14\,622$ upper segments. Including the reflected segments and a right half-plane closure gives $-4$ quarter turns, hence winding $-1$.

\paragraph{Justification of the closure.}
Let $s=1/2+it$ with $t\ge512$. The gamma recurrence on this line gives
\[
 |H(s)|\ge (1-2^{-3/2})\frac{t^2}{4\pi^2\zeta(5/2)}>0.012t^2.
\]
Here $\zeta(5/2)<1.35$ by summing ten terms and integrating the rest. Put $x=k+1/2$. For $x\ge10.5$ subtract the linear Taylor term in $(1-1/(4x^2))^{-s/2}$. For $f(v)=(1-v)^{-s/2}$ we have $f(0)=1$ and $f'(0)=s/2$. Separating $f(v)-1-f'(0)v$ on that tail and continuing gives
\[
 P-H=A+\frac{s}{8}\zeta(s,10.5)+C .
\]
The omitted $x=1/2$ term and the differences for $1.5\le x\le9.5$ give
$|A|\le1+2.1\int_0^{10.5}y^{3/2}dy<310$. The quadratic remainder is locally normally convergent for $\operatorname{Re}s>-1$, and
\[
 |C|\le\frac{|s(s+2)|}{128}(1-1/400)^{-9/4}\int_{9.5}^\infty y^{-5/2}dy
 <0.0002t^2 .
\]
To bound the middle term let $Y=\lceil t/4\rceil+1/2$, so $t/4\le Y\le0.253t$. The partial sum before $Y$ has modulus at most $2\sqrt Y$. By the Euler--Maclaurin formula of Section~\ref{sec:wind} with $M_0=1$ the tail has modulus at most
\[
 \frac{\sqrt Y}{t}+\frac{1}{2\sqrt Y}
 +\frac{|s|}{12Y^{3/2}}\left(1+\frac{|s+1|}{3/2}\right).
\]
Using $|s|,|s+1|\le1.001t$ gives
\[
 \frac{|\zeta(s,10.5)|}{\sqrt t}
 \le 2\sqrt{0.253}+\frac{\sqrt{0.253}+1}{512}
 +\frac{2(1.001)}3\left(\frac1{512}+\frac{2(1.001)}3\right)<1.5 .
\]
Thus $|P-H|/t^2<310/t^2+1.001\cdot1.5/(8\sqrt t)+0.0002<0.012$.

This proves $|P/H-1|<1$ on the remaining rays by conjugation, and finishes the test in dimension three.

\clearpage
\subsection{Zeros of the real projective plane through height 100}\label{sec:rp2fig}
The rectangle $[1/2,3]+i[0,100]$ contains exactly $26$ simple nonreal
zeros, four with $\operatorname{Re} s>2$. The leftmost gives $b(\mathbb{RP}^2)<0.769596$.
A zero at greater height could have smaller real part.

\begin{figure}[H]
\centering
\definecolor{copper}{HTML}{A4441C}
\begin{tikzpicture}[x=4.48cm,y=.098cm,font=\small]
 \fill[muted!7] (0,0) rectangle (.5,100);
 \fill[copper!5] (2,0) rectangle (3,100);
 \foreach \y in {10,20,...,100}{
   \draw[muted!22,line width=.3pt] (0,\y)--(3,\y);
   \node[left=2pt,font=\footnotesize] at (0,\y) {$\y$};
 }
 \foreach \x in {1,1.5,2.5,3}{
   \draw[muted!18,line width=.3pt] (\x,0)--(\x,100);
 }
 \draw[accent,dash pattern=on 4pt off 2.5pt,line width=.8pt] (.5,0)--(.5,100);
 \draw[copper,dash pattern=on 1.2pt off 2pt,line width=.8pt] (2,0)--(2,100);
 \node[above=3pt,accent] at (.5,100) {$\operatorname{Re} s=1/2$};
 \node[above=3pt,copper] at (2,100) {$\operatorname{Re} s=2$};
 \draw[ink,line width=.55pt] (0,100)--(0,0)--(3,0);
 \foreach \x in {0,0.5,1,1.5,2,2.5,3}{
   \draw[ink,line width=.45pt] (\x,0)--++(0,-2.5pt);
   \node[below=3pt,font=\footnotesize] at (\x,0) {$\x$};
 }
 \node[anchor=west] at (3.025,0) {$\operatorname{Re} s$};
 \node[anchor=south] at (0,102) {$\operatorname{Im} s$};
 \draw[ink,line width=1.15pt,line cap=round] (2,0) ++(-2.7pt,-2.7pt) --++(5.4pt,5.4pt)
                   (2,0) ++(-2.7pt,2.7pt) --++(5.4pt,-5.4pt);
 \draw[accent!75,line width=.45pt] (1.45,16.16324)--(1.67201,16.16324);
 \node[anchor=east,inner xsep=3pt,accent] at (1.45,16.16324) {$1.67201+16.16324i$};
 \draw[copper!80,line width=.45pt] (1.83,36.69671)--(2.13930,36.69671);
 \node[anchor=east,inner xsep=3pt,copper] at (1.83,36.69671) {$2.13930+36.69671i$};
 \draw[accent!75,line width=.45pt] (.769595,51.49326)--(1.00,51.49326);
 \node[anchor=west,inner xsep=3pt,inner ysep=1pt,fill=white,text=accent] at (1.00,51.49326) {$0.76960+51.49326i$};
 \foreach \x/\y in {
    1.672006/16.163243, 1.413994/23.571775, 1.841563/27.945944,
    1.038168/33.398387, 1.264299/41.148602, 1.298218/44.614818,
    0.769595/51.493262, 1.774442/54.864356, 1.926518/57.901455,
    1.173599/60.940152, 1.353173/63.647751, 0.999265/69.253016,
    1.340332/72.572594, 1.751270/75.458479, 1.686025/78.879936,
    1.342205/79.865240, 1.552376/83.377579, 1.177240/86.837189,
    1.210244/90.945786, 1.899185/93.680782, 0.822301/96.708372,
    1.969458/98.691693
 }{\filldraw[fill=accent,draw=white,line width=.45pt] (\x,\y) circle[radius=2.65pt];}
 \foreach \x/\y in {
    2.139302/36.696711, 2.302205/47.975823, 2.335618/67.584958,
    2.073451/88.259507
 }{\filldraw[fill=copper,draw=white,line width=.45pt] (\x,\y) circle[radius=2.65pt];}
 \draw[accent,line width=.5pt] (0.769595,51.493262) circle[radius=4.1pt];
\end{tikzpicture}
\caption{\small Nonreal zeros of $Z_{\mathbb{RP}^2}(s)$ for $0<\operatorname{Im} s\le100$.
The ring marks the zero closest to the dashed line in this range.
The dotted line marks the abscissa of absolute convergence. The cross marks
the pole at $s=2$. Reflection in the real axis gives the conjugate zeros.}
\label{fig:rp2}
\end{figure}
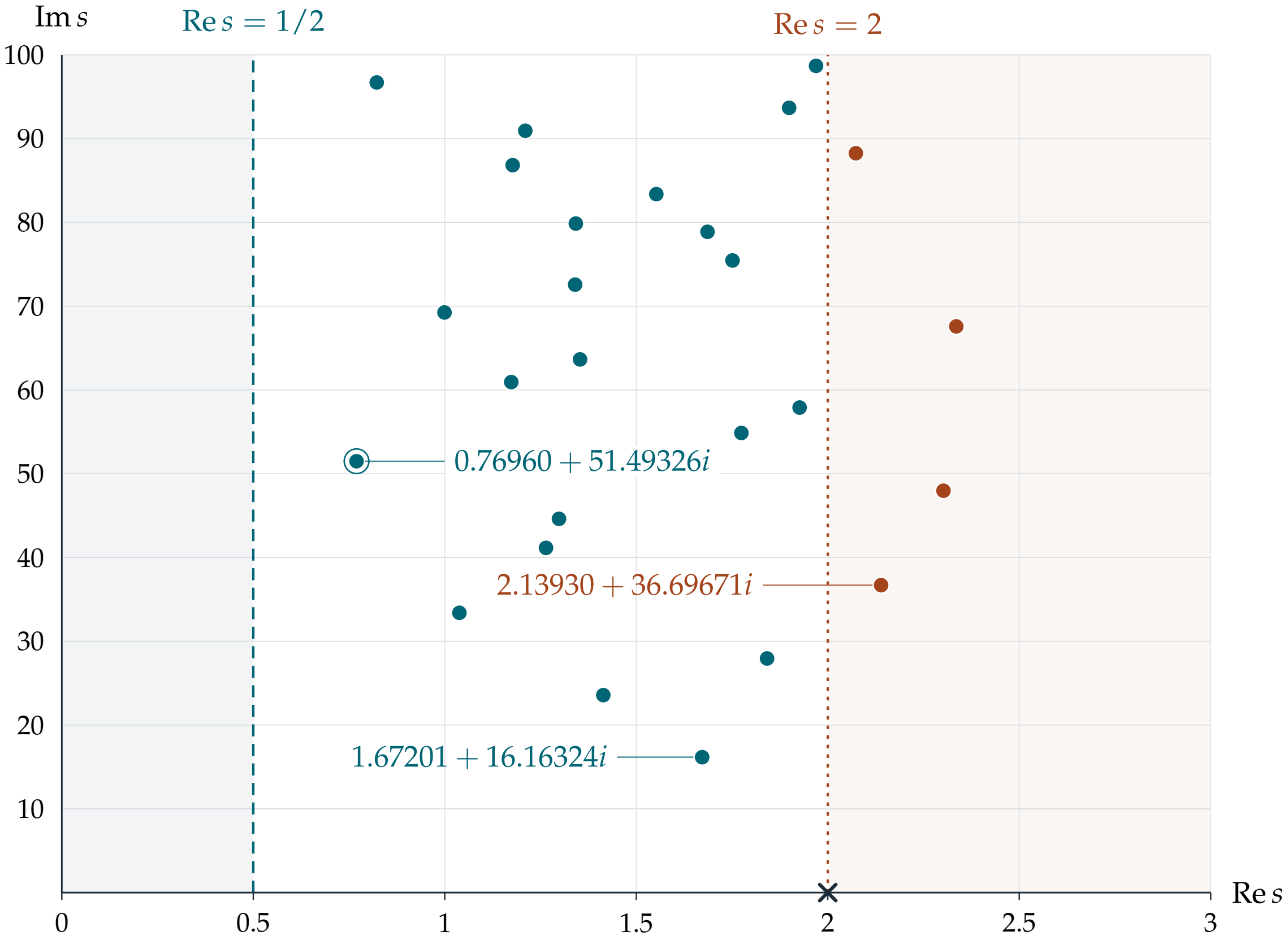

\noindent\textbf{Verification of Figure~\ref{fig:rp2}.}
In~\eqref{eq:three} take $d=2$, $a=1/4$. At $\operatorname{Re} s=3$ the tail after
the first term is bounded by
\[
 \left(\frac{81}{80}\right)^{3/2}
 \left(\frac{16}{81}+\int_{9/4}^{\infty}y^{-2}\,dy\right)
 <0.655<\frac{5/4}{(3/2)^{3/2}} .
\]
Indeed $x\ge9/4$ in the tail and $1-a^2/x^2\ge80/81$. Each ratio
to the first term decreases in modulus to the right. Thus there are
no zeros in $\operatorname{Re} s\ge3$.

The script \texttt{rp2.py} uses \texttt{rpmod.py} at 110 bits on the
counterclockwise rectangle $[1/2,3]+i[-100,100]$. It encloses
$U_X e^{-i(\operatorname{Im} s)\log X}=X^{\operatorname{Re} s-1}P(s)$. As for Figure~\ref{fig:cp2},
the upper vertical sides are split into blocks of height ten. For each
block and the top edge take $K=3+\lfloor t/4\rfloor$ with $t$ the largest
ordinate on that segment, $J=14$ and $M_0=13$. Conjugation and reversal
complete the path. The winding is $51$. The one simple pole gives $52$ zeros.

With $K=35$, $J=15$ and $M_0=25$ the program verifies winding one for
$U_X$ around each of $26$ disjoint squares of half-side $10^{-8}$ above
the real axis. They avoid the pole, so each contains a simple zero.
Together with their reflections they exhaust the count. The square at
$0.769595421+51.493261787i$ alone proves the stated upper bound.
Section~\ref{sec:projectcount} independently excludes nonreal zeros
in $\operatorname{Re} s\le1/2$, completing the coverage of the figure.

\clearpage
\section{A sharper bound for the complex projective plane}\label{sec:cpbound}
For $d=4$ take $\sigma=5/2$. Our comparison is $H(s)=\zeta(s-3)$. The pole of $P_2$ at $s=2$ now lies inside the contour and contributes to the count.

\subsection{The vertical segment through height 512}
For $t_0=0,8,\ldots,504$ use $K=\max(2,\lfloor(t_0+11)/4\rfloor-1)$, $J=14$ and $M_0=11$ on $[t_0,t_0+8]$ in Section~\ref{sec:pline}. The test uses
\[
 V_X=(2\pi X)^{-D}\Gamma(D)\cos(\pi D/2)\zeta(D).
\]
The script \texttt{cp\_low.py} accepts $15\,905$ upper segments. The full cyclic sum with the reflected segments and a right half-plane closure is $-12$ quarter turns, giving winding $-3$. We justify this closure by proving $|P_2-H|<|H|$ on the remaining rays. Conjugation reduces the proof to $t\ge512$.

\subsection{Comparison by discrete Fourier transforms}
Here we verify
\[
 |P_2(s)-\zeta(s-3)|<|\zeta(s-3)|,
 \qquad s=\sigma+it,\quad \sigma=5/2,\quad 512\le t\le524288.
\]
Put $\ell_n=-\tfrac12\log(1-n^{-2})$, $A_n=e^{\sigma\ell_n}$.
The difference is the absolutely convergent series
\[
 E(s)=-1+\sum_{n=2}^\infty n^{1/2-it}(e^{s\ell_n}-1).
\]
Indeed, its general form has $n^{3-s}$ in place of $n^{1/2-it}$ and converges locally normally for $\operatorname{Re}s>2$. The functional equation at $s-3=-1/2+it$ and the Euler product give, for any finite set of primes $\mathcal P$,
\[
 \frac{|\zeta(s-3)|}{t}\ge
 \frac{\zeta(3)}{2\pi\zeta(3/2)}
 \prod_{p\in\mathcal P}
 \frac{1+p^{-3/2}}{\sqrt{1+p^{-3}-2p^{-3/2}\cos(t\log p)}}.
\]
Here the exact gamma factor before division by $t$ is $|1/2-it|/(2\pi)$. Apply $|1-p^{-3/2+it}|\le1+p^{-3/2}$ at the other primes.

\paragraph{Tail of the difference.}
On a block $[T,U]$ put $H_N=1-N^{-2}$, $b=|\sigma+iT|/T$ and $z=3/2+iU$. Write $E_N$ for the sum through $N$, including the constant. Then
\begin{align*}
 Z_*&=\frac{N^{-1/2}}{T}+\frac{N^{-3/2}}2+
 \frac{|z|N^{-5/2}}{12}\left(1+\frac{|z+1|}{5/2}\right),\\
 \frac{|E-E_N|}{t}&\le R=\min\left\{
 \frac{bH_N^{-\sigma/2-1}}{\sqrt N},\quad
 \frac{bZ_*}2+\frac{b|\sigma+2+iU|}{8}H_N^{-\sigma/2-2}
 \frac{N^{-\sigma}}{\sigma}\right\}.
\end{align*}
Taylor's formula for $(1-v)^{-s/2}$ at $v=0$, with $v=n^{-2}$, gives the first bound by integrating $x^{-3/2}$ from $N$ to infinity. Retaining the linear term gives $(s/2)\zeta(s-1,N+1)$ and a quadratic remainder bounded by integrating $x^{-7/2}$. Euler--Maclaurin through $B_2$ starting at $N$ and subtracting $N^{1-s}$ bounds the Hurwitz zeta modulus by $Z_*$, using $\sup_{[0,1]}|B_2(v)|=1/6$ for the remainder.

\paragraph{Grid and interpolation.}
Take $w=\tfrac12\log T$, $f_n=w-\log n$ and set $F(t)=e^{iwt}E_N(\sigma+it)$. With $g_n=\min(1+A_n,|\sigma+iU|\ell_n A_n)$,
\[
 |F''(t)|\le D_2=w^2+\sum_{n=2}^N \sqrt n
 \left(g_n f_n^2+A_n\ell_n(2|f_n|+\ell_n)\right).
\]
Indeed $|e^{s\ell_n}-1|\le g_n$ by integration and the triangle inequality. Differentiate each paired term $\sqrt n\, e^{if_nt}(e^{s\ell_n}-1)$ twice. The integral remainder for linear interpolation between grid values at distance $h$ bounds the error by $D_2h^2/8$.

\paragraph{Fast evaluation with a bounded error.}
Let $m=(U-T)/h$ be even, $L=2m$, $t_0=(T+U)/2$, and $t_j=t_0+jh$ for $-m/2\le j\le m/2$.
For each term $A e^{ift}$ of $F$ choose an integer $k$ close to $-fhL/(2\pi)$ and check that $\delta=(f+2\pi k/(hL))(U-T)/2$ has $|\delta|<0.8$. Then
\[
 A e^{ift_j}=A e^{ift_0} e^{-2\pi i kj/L}
 \sum_{r=0}^{J-1}\frac{(i\delta)^r}{r!}\left(\frac{2j}{m}\right)^r+
 O_*\left(|A|\frac{0.8^J}{J!}\right),
\]
where the integral Taylor remainder for a real phase bounds the error $O_*(B)$ in modulus by $B$. For each $r$, collect the coefficients in bins indexed by $k$ modulo $L$ and use an unnormalized discrete Fourier transform with the negative sign. Combining the $J$ transforms gives approximations $V_j$ with error at most $B=0.8^J\sum|A|/J!$. Thus on every grid interval $[t_j,t_{j+1}]$,
\[
 \frac{|E(s)|}{t}\le
 \frac{\max(|V_j|,|V_{j+1}|)+B+D_2h^2/8}{t_j}+R .
\]

\paragraph{Parameters and outcome.}
Use the dyadic blocks $[2^a,2^{a+1}]$, $9\le a\le18$, subdividing each into equal blocks of length at most $32768$ with as few blocks as possible.
\[
\begin{array}{c|rrrr}
 a&9,10&11,12&13,14,15&16,17,18\\ \hline
 h&1/8&1/4&1/2&1
\end{array}
\]
Use $(N,J)=(4096,10)$ for $a\le13$ and $(2500,8)$ thereafter.
The file \texttt{fft.py} uses 85-bit ball arithmetic, including the transforms. Binary floating point proposes $k$ only, with the bound on $\delta$ checked separately. Each interval first uses the empty prime set, then appends successive primes up to $47$ as needed, enclosing each cosine over the full interval. In each case the upper bound for $|E|/t$ was strictly below the lower bound for $|\zeta(s-3)|/t$. This is a comparison on entire intervals, including endpoints.

\subsection{The remaining heights}
Let $t\ge 2^{19}$, $Y=\sqrt{t}$ and $B=Y/2$. In the sum for $E$, bound $|e^{s\ell_n}-1|$ by $2+3/n^2$ for $n\le B$. This follows from the mean value theorem for $(1-v)^{-5/4}$ with $0\le v\le1/4$. For $n>B$ use
$|s|(1-B^{-2})^{-9/4}/(2n^2)$ by integration. Summing gives
\[
 |E|\le10+\frac43(B+1)^{3/2}
 +|s|\frac{(1-B^{-2})^{-9/4}}{\sqrt{B-1}}
 <1.90Y^{3/2}<0.073t\le|H|.
\]
Here $3\sum_{n\ge2}n^{-3/2}\le6$ by integral comparison. Dividing the upper bound by $Y^{3/2}$ gives decreasing terms whose sum is below $1.891$ at $Y=\sqrt{2^{19}}$. Also $1.90/\sqrt{Y}\le1.90/2^{19/4}<0.073$. The last inequality uses $\zeta(3)>1.201$ and $\zeta(3/2)<2.613$ by summing 25 terms and bounding the latter tail by $\int_{25.5}^\infty x^{-3/2}dx$ using convexity. This completes the vertical test at $\sigma=5/2$.

\subsection{A zero beyond height 100}\label{sec:boxcp}
Figure~\ref{fig:cp2} stops at height 100. The following zero has smaller real part than all 21 nonreal zeros in that figure.
The file \texttt{box.py} uses $K=60$, $J=22$, $M_0=38$ at 150 bits to verify winding one for $U_X$ on a square of half-side $10^{-17}$ centered at
\[
 2.66707916406864831419+103.960999780374017661i.
\]
It uses the interval rule on the counterclockwise boundary of the square $[-1,1]+i[-1,1]$ before translation and scaling. There are 33 accepted segments. The nonvanishing normalization and absence of poles in the square give one simple zero inside, with real part less than $2.667079165$.

\subsection{The zero count for the three projective spaces}\label{sec:projectcount}
\begin{proof}[Proof of Theorem~\ref{thm:projective}]
The vertical tests in Sections~\ref{sec:rpbounds} and~\ref{sec:cpbound} together with Lemma~\ref{lem:sharpArc} show that $P/H$ is finite and nonzero on $\mathcal C_N$ for all sufficiently large $N$. The entire diameter line is free of zeros. For $\operatorname{Re} s\le\sigma$ we have $\operatorname{Re} D\ge3/2$, so the Euler products of $\zeta(D)$ and $\beta(D)$ do not vanish. The extra factor $2^{1-D}-1$ for $d=3$ is nonzero there. Hence $H$ has no poles in that half-plane, and its only zeros are the simple zeros of the respective trigonometric factors. They are $0,-2,-4,\ldots$ for $d=2,3$ and $1,-1,-3,\ldots$ for $d=4$.

Write $w$ for the winding of $P/H$, $p_P$ for the pole count of $P$ and $n_H,n_P$ for the two zero counts inside $\mathcal C_N$. By the argument principle, $n_P=w+p_P+n_H$, with all orders counted even at common zeros. The left endpoint $-2N-3/2$ gives the following counts.
\begin{center}
\begin{tabular}{@{}lrrrrr@{}}
\toprule
Space & $w$ & $p_P$ & $n_H$ & $n_P$ & Real zeros forced\\
\midrule
$\mathbb{RP}^2$ & $-1$ & $0$ & $N+1$ & $N$ & $N-1$\\
$\mathbb{RP}^3$ & $-1$ & $N+1$ & $N+1$ & $2N+1$ & $2N$\\
$\mathbb{CP}^2$ & $-3$ & $1$ & $N+2$ & $N$ & $N-1$\\
\bottomrule
\end{tabular}
\end{center}
For $d=2,4$, Section~\ref{sec:psigns} supplies a real zero in each interval $(-2r-2,-2r)$ for $1\le r<N$. For $d=3$ there are $N$ intervals between successive poles from $-2N-1$ to $-1$, each contributing at least two real zeros with multiplicities. In every row at most one zero remains. A nonreal pair would require two, so exhaustion by the half-disks excludes all nonreal zeros on the left.

To obtain a uniform gap, take $\epsilon$ from Lemma~\ref{lem:sharpArc}. All zeros in $\sigma\le\operatorname{Re} s\le\sigma+\epsilon$ lie in a compact rectangle, hence form a finite set by meromorphicity. Each has real part strictly greater than $\sigma$. The minimum of $\epsilon$ and the distances of these zeros from the line is therefore positive, giving $b>\sigma$.

Section~\ref{sec:rp2fig} gives the upper bound for $\mathbb{RP}^2$, and Corollary~\ref{cor:rpright} gives that for $\mathbb{RP}^3$. For $\mathbb{CP}^2$ the strip reaches $\operatorname{Re} s=2.75$. It contains the certified nonreal zero of Section~\ref{sec:boxcp}. The nonreal zeros in the strip therefore form a nonempty finite set, and all other nonreal zeros have larger real part. This proves the upper bound and attainment of the infimum.
\end{proof}

\section{Explicit counterexamples on flat two-tori}\label{sec:torus}

The half-plane bound fails for general compact homogeneous spaces, even
among flat two-tori. The underlying unboundedness phenomenon is known.
Str\"ombergsson and S\"odergren \cite[Proposition~1 and Remark~2]{SS}
showed that the supremum of the real parts of Epstein zeta zeros is
unbounded as the lattice varies in any fixed dimension at least two.
Their exponent on the squared length is \(-z\), so \(s=2z\) here.
In dimension two the reflection formula below immediately gives
unboundedness in the opposite direction as well. We give an explicit
family and locate every nonreal zero in two outer half-planes.

For an integer \(N\ge12\), let \(M_N\) be
\((\mathbb R/2\pi\mathbb Z)^2\) with constant metric matrix \(A_N^{-1}\),
where
\[
 A_N=\begin{pmatrix}1&1/2\\1/2&2^{2/N}\end{pmatrix},
 \qquad Q_N(m,n)=m^2+mn+2^{2/N}n^2.
\]
The determinant \(2^{2/N}-1/4\) is positive. The Fourier modes
\(e^{i(mx+ny)}\) have eigenvalues \(Q_N(m,n)\) for the nonnegative
Laplacian. Thus for \(\operatorname{Re} s>2\),
\[
 Z_{M_N}(s)=\sum_{(m,n)\in\mathbb Z^2\setminus\{(0,0)\}}Q_N(m,n)^{-s/2}.
\]
Rescaling each metric to unit area leaves its zeros unchanged.

\begin{theorem}\label{thm:torus}
For \(j\in\mathbb Z\) put \(t_{N,j}=(2j+1)\pi N/\log 2\). Each open
disk of radius one about either of the points
\[
 N+i t_{N,j},\qquad 2-N+i t_{N,j}
\]
contains exactly one simple zero of \(Z_{M_N}\). Its distance from the
center is less than \(40N\,3^{-N/2}\). These are all the nonreal zeros
in the union of \(\operatorname{Re} s\ge N-1\) and \(\operatorname{Re} s\le 3-N\). In particular, each \(M_N\)
has infinitely many nonreal zeros with \(\operatorname{Re} s<3-N\).
\end{theorem}

\begin{proof}
\emph{The six shortest vectors.}
Write \(r=\max(|m|,|n|,|m+n|)\) and \(Q_0=m^2+mn+n^2\).
The six vectors with \(r=1\) give two eigenvalues equal to \(1\)
and four equal to \(2^{2/N}\), counted with multiplicity. All other
nonzero vectors satisfy
\[
 Q_N\ge Q_0=\tfrac12\bigl(m^2+n^2+(m+n)^2\bigr)\ge 3r^2/4\ge3.
\]
Indeed the three numbers \(m,n,-m-n\) sum to zero, so after fixing
one of absolute value \(r\), the other two have squared sum at least
\(r^2/2\). For each integer \(r\ge1\) the boundary of the hexagon
defined by these three absolute values has \(6r\) lattice points.
Each of its six sides contains \(r+1\) points including both endpoints,
and the six vertices have been counted twice.

Separating the first six summands yields
\[
 Z_{M_N}(s)=H_N(s)+R_N(s),\qquad H_N(s)=2+4\exp(-s\log 2/N).
\]
For \(\operatorname{Re} s\ge N-1\) set \(p=(N-1)/2\). Comparison with the integral
of \(x^{1-2p}\) from \(2\) to infinity gives
\[
 |R_N(s)|\le 6(4/3)^p\sum_{r=2}^\infty r^{1-2p}
 \le 3^{-p}\left(12+\frac{24}{2p-2}\right)
 <15\cdot3^{-(N-1)/2}<\frac{\log 2}{N}.
\]
The last inequality holds at \(N=12\) by \(\log 2>2/3\), and
\(N3^{-(N-1)/2}\) decreases thereafter.

\emph{Localization on the right.}
The zeros \(s_j=N+i t_{N,j}\) of \(H_N\) are simple.
In the strip \(|\operatorname{Re} s-N|\le1\), choose \(j\) minimizing
\(|\operatorname{Im} s-t_{N,j}|\) and put \(z=(s-s_j)\log 2/N=x+iy\).
Then \(|y|\le\pi\), \(|x|<1/12\), and
\[
 |H_N(s)|=2|1-e^{-z}|
 =4e^{-x/2}\sqrt{\sinh^2(x/2)+\sin^2(y/2)}
 \ge \frac4\pi e^{-1/24}|z|\ge |z|.
\]
Here \(|\sinh(x/2)|\ge|x|/2\) and
\(|\sin(y/2)|\ge |y|/\pi\). Thus \(|H_N|>|R_N|\) outside the
open unit disks in this strip, including their boundaries. The disks
are disjoint since successive centers are \(2\pi N/\log 2\) apart.
Rouch\'e's theorem gives one simple zero in each disk. For
\(\operatorname{Re} s\ge N+1\), the reverse triangle inequality gives
\[
 |H_N(s)|\ge 2(1-e^{-\log 2/N})\ge \log 2/N,
\]
where the last bound follows from the preceding estimate at \(s_j+1\).
There are therefore no other zeros in \(\operatorname{Re} s\ge N-1\).
At a zero in a disk, the same estimates give
\[
 |s-s_j|\le\frac{N}{\log 2}|R_N(s)|
 <\frac{15\sqrt3}{\log 2}N\,3^{-N/2}<40N\,3^{-N/2}.
\]

\emph{Reflection in dimension two.}
For any real symmetric positive definite \(2\times2\) matrix \(A\),
write \(D=\det A\), \(B=A/\sqrt D\), and
\[
 E_A(s)=\sum_{0\ne v\in\mathbb Z^2}(v^{\mathsf T}Av)^{-s/2},
 \qquad
 \theta_B(t)=\sum_{v\in\mathbb Z^2} e^{-\pi t v^{\mathsf T}Bv}.
\]
The determinant of \(B\) is one. Poisson summation for the Gaussian
gives \(\theta_B(t)=t^{-1}\theta_{B^{-1}}(1/t)\), since its Fourier
transform in the convention \(e^{-2\pi i x\cdot\xi}\) is
\(t^{-1}\exp(-\pi \xi^{\mathsf T}B^{-1}\xi/t)\).
The matrix \(J=\left(\begin{smallmatrix}0&-1\\1&0\end{smallmatrix}\right)\)
preserves \(\mathbb Z^2\) and satisfies \(J^{\mathsf T} B J=B^{-1}\).
Hence \(\theta_B(t)=t^{-1}\theta_B(1/t)\).

Since \(E_B(s)=D^{s/4}E_A(s)\), termwise Mellin integration for
\(\operatorname{Re} s>2\), followed by splitting at \(1\) and substituting \(t\mapsto1/t\)
in the lower integral, gives
\begin{align*}
 \pi^{-s/2}\Gamma(s/2)D^{s/4}E_A(s)
 &=\int_0^\infty(\theta_B(t)-1)t^{s/2-1}\,dt\\
 &=\frac{2}{s-2}-\frac{2}{s}
   +\int_1^\infty(\theta_B(t)-1)
       \bigl(t^{s/2}+t^{1-s/2}\bigr)\frac{dt}{t}.
\end{align*}
The last integral is entire by exponential decay. This gives
meromorphic continuation and invariance of the completed function under
\(s\mapsto 2-s\). At nonreal points the completion factors are finite
and nonzero. Conjugation symmetry therefore pairs each nonreal zero
\(\rho\) of \(E_A\) with \(2-\overline{\rho}\) of equal multiplicity.
Applying this to \(A_N\) proves all the left-hand assertions.
\end{proof}

The estimate is uniform in the height index \(j\). For example,
\(M_{24}\) has infinitely many simple zeros at distance less than
\(0.002\) from the points \(-22+24(2j+1)\pi i/\log 2\).
For each fixed \(N\) the real parts of the nonreal zeros are bounded.
Their unbounded excursion to the left occurs as the metric varies.

\paragraph{The square torus.}
For comparison, the identity matrix gives
\[
 E_I(s)=4\zeta(s/2)L(s/2,\chi_{-4}),
\]
where \(\chi_{-4}\) is the nonprincipal character modulo four.
Indeed the Gaussian integers form a Euclidean domain, so each nonzero
ideal has four generators and the norm of \((m+in)\) is \(m^2+n^2\).
Putting \(z=s/2\), the Euler factors of the ideal sum are
\((1-2^{-z})^{-1}\) at \(2\), \((1-p^{-z})^{-2}\) for
\(p\equiv1\bmod4\), and \((1-p^{-2z})^{-1}\) for \(p\equiv3\bmod4\).
These follow by factoring \(X^2+1\) modulo each prime and give the
displayed identity first for \(\operatorname{Re} z>1\), then by continuation.
Neither factor has a nonreal pole. Thus the bound \(\operatorname{Re} s\ge1/2\)
for all nonreal zeros of \(E_I\) is equivalent, by reflection, to
\(1/4\le\operatorname{Re} z\le3/4\) for all nonreal zeros of both factors.
Zeros of \(\zeta(z)\) on \(\operatorname{Re} z=1/2\) give zeros on \(\operatorname{Re} s=1\).

\section{Which manifolds satisfy the bound?}\label{sec:last}

\subsection{A criterion for further projective cases}
For any fixed $m\ge2$, Theorem~\ref{thm:left} shows that the
critical line has at most finitely many zeros. Theorem~\ref{thm:sign}
excludes a real one. Assume the line contains no zeros and write
$w_m$ for the winding of $G_m$ on $\Gamma_N$ for all sufficiently
large $N$. This stabilizes since the two unbounded parts of the
line and the closing arcs eventually map into the right half-plane.
For the same reason the argument principle used above gives
\[
 \#\{\text{zeros of }P_m\text{ inside }\Gamma_N\}=N+1+w_m.
\]
At least $N$ are real. In particular $w_m\ge-1$ and $w_m=-1$
suffices for the strict half-plane claim. The latter equality
also gives precisely one simple zero per negative interval and
no further zeros in $\operatorname{Re} s\le1/2$. A larger winding alone would
not imply a nonreal exception, since additional real zeros or
higher real multiplicities could account for the difference.

For each fixed $m\ge2$, strictness for all nonreal zeros is
equivalent to $b(\mathbb{CP}^m)>1/2$ by the finiteness result up
to $3/4$. The same argument gives a gap for each round $S^n$,
$n\ge2$. A gap uniform in the dimension is a separate question.

\subsection{Geometry and spectral restrictions}
Isospectral metrics and constant rescalings give the same answer to
Question~\ref{q:class}. The flat tori in Theorem~\ref{thm:torus} show that
even homogeneity and nonnegative sectional curvature together do not
suffice. In every dimension $n\ge2$ the round sphere satisfies the strict
bound. The four complex projective examples show that the sectional
curvature can also be positive and nonconstant.

\subsection{Variation among flat metrics}
The matrices $A_N$ converge to the matrix of the
hexagonal quadratic form $u^2+uv+v^2$, but
$b(M_N)\le3-N\to-\infty$. The limiting form has a zero-free
right half-plane by the first-term argument of
Section~\ref{sec:right}, grouping its shortest shell. Reflection
then bounds the real parts of its nonreal zeros from below. Thus
$b$ is not lower semicontinuous, even on the flat two-tori.
The same example works after area normalization.

\begin{corollary}\label{cor:torus}
In each dimension $d\ge2$, the covolume-one lattices $L$ for which
$b(\mathbb R^d/L)<0$ form an open dense set of full invariant measure.
In particular the lattices satisfying the proposed weak bound lie
in a closed nowhere dense set of measure zero.
\end{corollary}
\begin{proof}
The full-measure assertion follows from Str\"ombergsson and
S\"odergren \cite[Proposition~1]{SS} by the reflection in
Section~\ref{sec:history}. Every nonempty open set of the space of
unimodular lattices has positive invariant measure, since this
measure is induced by Haar measure on $\mathrm{SL}_d(\mathbb R)$.
This proves density.

For openness, the same reflection shows that the condition is
equivalent to a nonreal zero of $E_L(z)$ in $\operatorname{Re} z>d/2$.
Enclose such a zero in a closed disk in this half-plane missing
the real axis and having zero-free boundary. Write $L=B\mathbb Z^d$
and perturb the basis matrix $B$ in $\mathrm{SL}_d(\mathbb R)$.
For nearby matrices $B'$ one has $|B'v|\ge c|v|$ with $c>0$
independent of $v$. The series $\sum_{v\ne0}|B'v|^{-2z}$ thus
converges uniformly on the disk and in $B'$ by comparison with
$\sum_{v\ne0}|v|^{-2\sigma_0}$, where $\sigma_0>d/2$ is the
minimum real part on the disk. Its values on the boundary vary
uniformly continuously at $B$. Rouch\'e's theorem preserves the
zero count for every sufficiently small perturbation. This is an
open condition on bases and descends to the quotient by changes
of lattice basis.
\end{proof}

\paragraph{Further questions.}
Can the continuous variation of dimension used for spheres
in~\cite[\S\S13--19]{XuXu} exclude boundary zeros and prove $w_m=-1$ for all $m\ge6$?
Can a sign and winding argument treat $\mathbb{RP}^n$ for $n\ge4$,
$\mathbb{HP}^m$ for $m\ge2$ and the Cayley plane? More broadly, does any
geometrically specified class of positively curved manifolds beyond
the symmetric spaces satisfy the same bound? A proof must control nonreal
zeros globally. In Theorem~\ref{thm:torus} the first six modes locate
the candidate zeros, but certifying them requires a bound on the
whole remaining series.

\section*{Verification and scope of the calculations}
\phantomsection\addcontentsline{toc}{section}{Verification and scope of the calculations}
The archive includes the programs and logs. For the spherical upper
bounds in Table~\ref{tab:sharp}, the directory \texttt{sphere-py} contains
the disk checks from~\cite[\S21]{XuXu}. Run \texttt{checkexamples.py}
for $S^2,S^4,S^5$ and \texttt{checkplot.py} with \texttt{plotzeros.csv}
for the sharper $S^3$ bound. The proof of the lower bound for spheres
is given in~\cite{XuXu}.

The script \texttt{real\_checks.py}
checks the special values, moments and bounds in Sections~\ref{sec:real}
and~\ref{sec:positive} with exact fractions.
The programs \texttt{high.py}, \texttt{wind.py} and \texttt{cp2.py} check
Table~\ref{tab:tail}, Proposition~\ref{prop:wind} and Figure~\ref{fig:cp2},
respectively, at 110 bits. The program \texttt{rp2.py} checks
Figure~\ref{fig:rp2} at the same precision. For Theorem~\ref{thm:projective}, the vertical
windings use \texttt{rpwind.py}, \texttt{rp3.py} and \texttt{cp\_low.py}
at 110 bits. The remaining tests use \texttt{rphigh.py} at 90 bits,
\texttt{fft.py} at 85 bits and \texttt{box.py} at 150 bits. We used
CPython 3.12.14, \texttt{python-flint} 0.9.0 and FLINT 3.6.0.
The checks use ball enclosures before decimal formatting and exact
integer winding sums. An inconclusive check stops the relevant program.
These computer-assisted results depend on the arithmetic and its implementation.
This manuscript has not undergone external peer review.

\clearpage
\phantomsection
\medskip
\noindent\begin{minipage}{\linewidth}
\small
\textbf{Hao Xu}\\
Chongqing University of Technology\\
\href{mailto:haoxu@cqut.edu.cn}{\texttt{haoxu@cqut.edu.cn}}
\end{minipage}
\end{document}